\documentclass[11pt,reqno,oneside]{amsart}

\usepackage{amsmath,amssymb,amsthm}
\usepackage{graphicx}
\usepackage{mathtools}
\usepackage{tikz}

\usepackage[
a4paper,
hmargin={2.54cm,2.54cm},
vmargin={3.175cm,3.175cm},
headheight=15pt
]{geometry}

\usepackage[
backend=biber,
style=numeric,
sorting=nyt,
maxbibnames=99
]{biblatex}
\usepackage{fancyhdr}
\newcommand{\bigSigma}{\mathord{\scalebox{1.3}{$\Sigma$}}}

\usepackage{hyperref}
\hypersetup{colorlinks=true}

\newtheorem{theorem}{Theorem}[section]
\newtheorem{proposition}{Proposition}[section]
\newtheorem{lemma}{Lemma}[section]
\newtheorem{definition}{Definition}[section]
\newtheorem{example}{Example}[section]
\newtheorem{remark}{Remark}[section]
\newtheorem{corollary}{Corollary}[section]

\begin{document}

	\title{Prescribed Conformal Resistance Curvature Flow on Graphs}
	\author{Wenhuang Chen}
    \address{School of Mathematical Sciences, Fudan University, Shanghai 200433, China}
    \email{1518101137@qq.com}
    \author{Bobo Hua}
    \address{School of Mathematical Sciences, LMNS, Fudan University,
    	Shanghai 200433, China}
    \email{bobohua@fudan.edu.cn}
\date{}
	\begin{abstract}
Resistance curvature, introduced by Devriendt and Lambiotte,
is defined in terms of the effective resistance of a graph.
In this paper, we develop a vertex conformal theory for
resistance curvature and introduce a prescribed conformal
curvature flow. We establish conformal rigidity, characterize
attainable curvatures, and determine the long-time behavior
of the flow for arbitrary prescribed curvatures.
The key ingredient is to realize the prescribed curvature
flow as the negative gradient flow of a convex functional.
As an application, we characterize attainable
nonnegative resistance curvatures on finite grids with both dimensions odd.
	\end{abstract}

	\maketitle

	\noindent\textbf{Keywords:} prescribed curvature flow; relative resistance; resistance  curvature; spanning-tree polytope


	\section{Introduction}
	
	The Ricci flow, introduced by Hamilton \cite{Hamilton},
	has motivated extensive research on discrete curvature flows.
	Chow and Luo \cite{ChowLuo} introduced the combinatorial
	Ricci flow on triangulated surfaces and gave a new proof
	of Thurston's circle packing theorem.
	Luo \cite{LuoYamabe} introduced the combinatorial Yamabe flow
	based on vertex scaling of piecewise flat metrics.
    Beyond triangulated surfaces, curvature flows on graphs
	have been developed based on Ollivier Ricci curvature
	\cite{Ollivier,LinLuYau}, with well-posedness and convergence
	results in both continuous-time \cite{BaiEtAl} and
	discrete-time \cite{LiMunch} settings.
	Curvature flows based on Bakry--\'Emery curvature were
	studied in \cite{CushingEtAl,HuaLinWang}. More recently, flows with prescribed Lin--Lu--Yau Ricci
	curvature were studied on finite graphs \cite{LinLiu}
	and infinite graphs \cite{HuaLinLiu}. Dawkins et al.\ \cite{DawkinsEtAl} introduced the
	Ricci--Foster flow based on effective resistance,
	whose prescribed-curvature version was studied
	from a convex variational perspective in \cite{ChenHuaRicciFoster}.
	
	We recall the resistance curvature
	introduced by Devriendt and Lambiotte \cite{DevriendtLambiotte}
	in terms of effective resistance.
	Throughout this paper, $G=(V,E)$ denotes a finite,
	connected, simple graph with $|V|\ge 2$, equipped with
	positive conductances $c\in\mathbb R_{>0}^{E}$.
	Denote by $\omega_{ij}$ the effective resistance between
	vertices $i$ and $j$. For each edge $(i,j)\in E$, let
	$r_{ij}=c_{ij}\omega_{ij}$ denote its relative resistance.
	Throughout this paper, we focus on their vertex curvature,
	given by
	\[
	p_i(c)=1-\scalebox{1.2}{$\frac12$}
	\sum_{j\sim i}r_{ij}(c).
	\]
	This curvature satisfies
	$\sum_{i\in V}p_i(c)=1$, and is invariant under uniform
	scaling of the conductances.
	
	From a geometric and analytic perspective,
	Devriendt et al.\ \cite{DevriendtOttoliniSteinerberger}
	established an equivalent formulation of resistance curvature
	via the inverse of the resistance distance matrix and
	investigated its connections with diameter bounds,
	spectral gaps and random walks.
	Sun et al.\ \cite{SunYangXu} resolved the minimum constant
	resistance curvature conjecture for the unnormalized curvature.
	From a combinatorial perspective, Devriendt \cite{Devriendt}
	related resistance curvature to Hamiltonicity, toughness
	and matchings, and characterized resistance nonnegativity
	in terms of the spanning-tree and matching polytopes;
	see also \cite{AgrahariEtAl,GuoSunYang,Garcia}.
	In the context of complex networks, Mondal et al.\
	\cite{MondalEtAl} compared resistance curvature with other
	notions of discrete curvature and examined their relationships
	with network structure and connectivity.

	Recall that the resistance Ricci flow introduced by
	Devriendt and Lambiotte \cite{DevriendtLambiotte} is given by
	\[
	\frac{d\omega_{ij}}{dt}=-2(p_i+p_j),\qquad i\ne j.
	\]
	Let $Q$ be the weighted graph Laplacian and
	$\Omega=(\omega_{ij})_{i,j\in V}$.
	Although the flow can be written as
	$
	\dfrac{d\Omega}{dt}
	=-\nabla_\Omega\operatorname{tr}
	\left(\frac12\Omega Q\Omega\right),
	$
	the gradient-flow structure is only formal,
	since differentiation with respect to $\omega_{ij}$,
	$i<j$, treats $Q$ as fixed despite its dependence on $\Omega$. In terms of conductance, the above flow takes the form
	\[
	\frac{dc_{ij}}{dt}
	=2c_{ij}(k_i p_i+k_j p_j)
	-2\sum_{k\sim i,j}c_{ik}c_{kj}p_k,
	\qquad i\ne j,
	\]
	where $k_i=\sum_{j\sim i}c_{ij}$.
	As the flow acts on all vertex pairs, it may generate
	positive or negative conductances between nonadjacent vertices, and thus alter the underlying graph.
	
	In this paper, we introduce a
	\emph{prescribed curvature flow} that evolves conductances
	within a fixed graph, given prescribed curvature $P\in \mathbb{R}^V,$
	\begin{equation}\label{eq:intro-conductance-flow}
		\frac{dc_{ij}}{dt}
		=\frac12 c_{ij}(p_i-P_i+p_j-P_j),
		\qquad (i,j)\in E.
	\end{equation}
	The gradient-flow structure of this flow is not immediately
	apparent and is revealed through the connection between
	effective resistance and random spanning trees
	\cite{BurtonPemantle,LyonsPeres}.
	
	Let $\mathcal T(G)$ denote the set of spanning trees of $G$
	and $\mathbf 1_T$ the edge-indicator vector of $T$.
	In the logarithmic conductance variables $u=\ln c$, define
	the log-partition function
	\[
	H(u)=\ln\sum_{T\in\mathcal T(G)}
	e^{\langle u,\mathbf 1_T\rangle}.
	\]
	As shown in \cite{ChenHuaRicciFoster}, the relative resistance
	vector admits the gradient representation $r(c)=\nabla H(u)$.	
	Let $A\in\mathbb R^{V\times E}$ defined by $A_{ie}=\mathbf 1_{\{i\in e\}}$, and define the affine
	map $\Phi(x)=\mathbf 1_V-\frac12 Ax$.
	The resistance curvature can then be expressed as
	\[
	p(c)=\Phi(r(c))=\mathbf 1_V-\frac12 A\nabla H(u).
	\]
	
	While resistance curvature is defined on vertices,
	the prescribed-curvature flow evolves edge conductances.
	In logarithmic conductance variables, the flow reads
	\[
	\dot u=\frac12 A^\top(p-P),
	\]
	which suggests reformulating the edge evolution as a flow
	on the vertex space.
	
	In Riemannian geometry, conformal deformation
	$g=e^{2\varphi}g^0$ plays a fundamental role in the
	Yamabe problem and the prescribed-curvature problem
	\cite{KazdanWarner,SchoenYau}.
	As a discrete counterpart, Luo \cite{LuoYamabe}
	introduced vertex scaling for PL metrics and the
	combinatorial Yamabe flow.
	Bobenko et al.\ \cite{BobenkoPinkallSpringborn}
	developed a new variational interpretation and
	established global rigidity.
	Discrete uniformization theorems for Euclidean and
	hyperbolic polyhedral surfaces were established in
	\cite{GuLuoSunWu,GuGuoLuoSunWu}.
	For recent developments on prescribed curvature and
	conformal rigidity, see
	\cite{IzmestievProsanovWu,DaiWu}.
	
	For weighted graphs, Jakobson et al.\ \cite{Jakobson}
	introduced the conformal deformation
	$\widetilde w_{ij}=w_{ij}e^{h_i+h_j}$ for function $h$
	and established the conformal covariance of adjacency
	matrices and edge Laplacians.
	Similar vertex scalings of edge weights arise in
	dimer models \cite{KenyonOkounkovSheffield}
	and Doob transforms of random walks on electrical
	networks \cite{BerestyckiVanEngelenburg,Rey}.
	
	Inspired by the above conformal framework, we introduce
	the \emph{vertex conformal deformation}
	\begin{equation}\label{eq:intro-conformal}
		c_{ij}(f)=c^0_{ij}e^{-\frac12(f_i+f_j)},
		\qquad (i,j)\in E,
	\end{equation}
	where $c^0$ is a positive background conductance assignment
	and $f\in\mathbb R^V$ is the conformal factor.
	In logarithmic conductance variables, this deformation
	takes the form $u(f)=u^0-\frac12 A^\top f$, yielding
	\[
	\nabla_f H(u(f))=p(f)-\mathbf 1_V.
	\]
	
	In the conformal variable $f$, the curvature map
	$p(f)=p(c(f))$ is the gradient of the convex potential
	$
	F(f)=H(u(f))-H(u^0)+\langle\mathbf 1_V,f\rangle.
	$
	Consequently, the \emph{prescribed resistance curvature flow}
	\begin{equation}\label{eq:intro-flow}
		\frac{df}{dt}=P-p(f)=-\nabla\bar F(f),
		\qquad \bar F(f)=F(f)-\langle P,f\rangle,
	\end{equation}
	is a convex gradient flow inducing
	\eqref{eq:intro-conductance-flow}. The conformal parametrization transfers the evolution
	from the edge space to the vertex space $\mathbb R^V$,
	which coincides with the ambient space of vertex curvature.
	
	In this paper, we develop a vertex conformal theory for
	resistance curvature on finite graphs and introduce a
	prescribed curvature flow within a fixed conformal class.
	We establish conformal rigidity on biconnected graphs
	and characterize the set of attainable curvatures.
	We further characterize the
	long-time behavior of the flow for arbitrary targets.
	On finite grids, we realize an explicit corner curvature and
	classify all attainable nonnegative curvatures in the odd case.

	\medskip
	
	The spanning-tree representation of curvature naturally leads
	to the \emph{curvature polytope}
	\[
	C(G)=\operatorname{conv}
	\{\Phi(\mathbf 1_T):T\in\mathcal T(G)\},
	\]
	which is the affine image of the spanning-tree polytope
	\cite{Edm70}.
	The characterization of attainable curvatures is closely related
	to the spanning-tree approach in \cite{Devriendt} and the
	mean-parameter theory of finite exponential families
	\cite{Birch,WainwrightJordan}.
	
	Let $[c^0]=\{c(f):f\in\mathbb R^V\}$ denote the vertex
	conformal class of $c^0$, and set $N=\ker\nabla^2F(0)$.
	We denote by $\operatorname{ri}C(G)$ and
	$\operatorname{relbd}C(G)$ the relative interior and
	relative boundary of $C(G)$, respectively.
	
	Our first result characterizes the attainable resistance
	curvatures within a fixed conformal class and establishes
	conformal rigidity on biconnected graphs.
	Recall that a connected graph $G=(V,E)$ is called
	\emph{biconnected} if $G-v$ is connected for every $v\in V$.
	
	\begin{theorem}[See Corollary~\ref{thm:rigidity} and Theorem~\ref{thm:attainability}]
		\label{thm:intro-rigidity}
		Fix a positive background conductance
		$c^0\in\mathbb R_{>0}^{E}$. Then
		\begin{enumerate}
			\item[(i)]
			The image of the conformal class $[c^0]$ under the
			curvature map $p$ is precisely
			\[
			p([c^0])=\operatorname{ri}C(G).
			\]
			
			\item[(ii)]
			For every $P\in\operatorname{ri}C(G)$, there exists
			a unique conformal factor $f^*\in N^\perp$ satisfying
			$p(f^*)=P$.
			
			\item[(iii)]
			If $G$ is biconnected, then for any vertex
			conformally equivalent conductances $c$ and $\tilde c$,
			\[
			p(c)=p(\tilde c)
			\quad\Longleftrightarrow\quad
			\tilde c=\lambda c\ \text{for some }\lambda>0.
			\]
		\end{enumerate}
	\end{theorem}

	We next investigate the long-time behavior of the prescribed
	curvature flow, including the case where the target curvature
	cannot be realized by positive conductances.
	
	\begin{theorem}[See Proposition~\ref{prop:existence}, Theorem~\ref{thm:interior}, and  Theorem~\ref{thm:projection}]
		\label{thm:intro-convergence}
		For any prescribed curvature $P\in\mathbb R^V$ and
		initial value $f(0)\in\mathbb R^V$, the flow
		\eqref{eq:intro-flow} admits a unique global solution.
		Let $P^*$ be the closest point to $P$ in $C(G)$
		with respect to the Euclidean norm. Then
		\[
		\lim_{t\to\infty}p(f(t))=P^*,
		\qquad
		\lim_{t\to\infty}\frac{f(t)}{t}=P-P^*.
		\]
		Moreover, the following assertions hold.
		\begin{enumerate}
			\item[(i)]
			If $P\in\operatorname{ri}C(G)$ and $f(0)\in N^\perp$,
			then $f(t)$ converges exponentially to the unique
			conformal factor $f^*$ given in
			Theorem~\ref{thm:intro-rigidity}.
			
			\item[(ii)]
			If $P\in\operatorname{relbd}C(G)$, then
			$\|f(t)\|\to+\infty$ as $t\to+\infty$.
		\end{enumerate}
	\end{theorem}
	
	Thus, the curvature polytope governs both the attainability
	of prescribed curvatures and the asymptotic behavior of
	the flow.
	
	As an application of the above theory, we investigate
	prescribed nonnegative resistance curvature on
	$G=P_m\times P_n$. Here $P_m$ denotes the path on $m$ vertices and $\times$
	denotes the Cartesian product of graphs. Following Devriendt \cite{Devriendt}, a graph is called
	\emph{resistance nonnegative} (RN) if it admits positive
	conductances with nonnegative vertex resistance curvature.
	Devriendt \cite[Conjecture~6.8]{Devriendt} conjectured that
	$P_m\times P_n$ is RN for all $m,n\ge 2$,
	which has since been proved by combinatorial methods
	\cite{AgrahariEtAl,GuoSunYang}.
	We provide an alternative proof via the prescribed resistance
	curvature flow and further characterize the attainable
	nonnegative curvatures when both $m$ and $n$ are odd.
	A key ingredient in our proof is a quantitative oscillation
	estimate for the spanning-tree log-partition function, see Lemma~\ref{lem:oscillation},
	which yields the coercivity of the prescribed-curvature
	energy on $N^\perp$.
	
	Let $\mathcal C$
	denote the set of its four corners of $P_m\times P_n.$
	Define the \emph{corner curvature} $P^0$ by
	\[
	P_i^0=
	\begin{cases}
		\scalebox{1.2}{$\frac14$}, & i\in\mathcal C,\\
		0, & i\notin\mathcal C.
	\end{cases}
	\] When $m$ and $n$ are both odd, let $V=B\sqcup W$ be the
	bipartition with all four corners in $B$, so that
	$|B|=|W|+1$.
	By the bipartite Gauss--Bonnet identity, every nonnegative
	resistance curvature vector $P$ satisfies
	\begin{equation}\label{eq:intro-grid-target}
		P_i\ge0,\quad i\in B;\qquad
		P_j=0,\quad j\in W;\qquad
		\sum_{i\in B}P_i=1.
	\end{equation}
	The following is the characterization of resistance curvature on a finite grid.
	\begin{theorem}[See Theorem~\ref{thm:grid-convergence}, Theorem~\ref{thm:corner}, and Theorem~\ref{thm:grid-classification}]
		\label{thm:intro-grid}
		Let $G=P_m\times P_n$ with $m,n\ge2$ and fix
		$c^0\in\mathbb R_{>0}^{E}$. Then
		\begin{enumerate}
			\item[(i)]
			$P^0\in\operatorname{ri}C(G)$.
			For any $f(0)\in N^\perp$, the flow with target $P^0$
			converges exponentially to the unique solution
			$f^*\in N^\perp$ of $p(f^*)=P^0$.
			
			\item[(ii)]
			If $m,n$ are odd and $P$ satisfies
			\eqref{eq:intro-grid-target}, then the flow with
			target $P$ satisfies $p(f(t))\to P$ as $t\to\infty$
			if and only if
			\[
			P_i\le\frac12,\qquad i\in B.
			\]
			
			\item[(iii)]
			Under the assumptions of (ii), $P$ is realizable
			by positive conductances if and only if
			\[
			P_i<\frac12,\quad i\in B,
			\qquad P_i>0,\quad i\in\mathcal C.
			\]
			In this case, for any $f(0)\in N^\perp$, the flow
			with target $P$ converges exponentially to the
			unique solution $f^*\in N^\perp$ of $p(f^*)=P$.
		\end{enumerate}
	\end{theorem}

	The paper is organized as follows:
	Section~\ref{sec:curvature} reviews the basic properties
	of resistance curvature and its spanning-tree representation.
	Section~\ref{sec:conformal} develops the vertex conformal
	structure and establishes conformal rigidity.
	Section~\ref{sec:flow} introduces the prescribed curvature
	flow and its variational structure.
	Section~\ref{sec:convergence} characterizes attainable
	curvatures and establishes the long-time behavior of the flow.
	Finally, Section~\ref{sec:bipartite} investigates nonnegative
	resistance curvature on bipartite graphs, with particular
	emphasis on grids.

\section{The vertex resistance curvature}\label{sec:curvature}

Throughout this paper $G=(V,E)$ is a finite, connected, simple graph with $n=|V|$ vertices, and
$c=(c_e)_{e\in E}\in\mathbb R_{>0}^E$ is a positive conductance on $G$. For two vertices $i,j\in V$, let
$\omega_{ij}$ denote the effective resistance between $i$ and $j$ in the weighted graph $(G,c)$, and write
$\Omega=(\omega_{ij})_{i,j\in V}$ for the \emph{effective resistance matrix}, which is invertible.

The following is the definition of resistance curvature.
\begin{definition}\label{def:vertex-curvature}
	The \emph{resistance curvature} $\kappa_R\in\mathbb R^{V}$ of $(G,c)$ is the solution of the linear system
	\begin{equation}\label{eq:curvature-system}
		\Omega\,\kappa_R=\mathbf 1,
	\end{equation}
	that is, $\kappa_R=\Omega^{-1}\mathbf 1$. The \emph{normalized resistance curvature} is
	\begin{equation}\label{eq:normalized-curvature}
		p=\frac{\kappa_R}{\langle\mathbf 1,\kappa_R\rangle}
		=\frac{\Omega^{-1}\mathbf 1}{\langle\mathbf 1,\Omega^{-1}\mathbf 1\rangle},
	\end{equation}
	so that $\langle\mathbf 1,p\rangle=1$. We work with the normalized curvature $p$.
\end{definition}

An alternative (equivalent) definition of resistance curvature,
due to Devriendt and Lambiotte \cite{DevriendtLambiotte}, is given by the relative resistance.
\begin{definition}
	\label{def:resistance-form}
	For an edge $e=(i,j)\in E$, the \emph{relative resistance} of $e$ is
	\begin{equation}\label{eq:relative-resistance}
		r_e:=c_{ij}\,\omega_{ij}.
	\end{equation}
	The normalized resistance curvature then admits the equivalent description
	\begin{equation}\label{eq:sum-form}
		p_i(c)=1-\frac12\sum_{j\sim i}r_{ij}(c).
	\end{equation}
\end{definition}

The normalization $\langle\mathbf 1,p\rangle=1$, equivalently $\sum_{i\in V}p_i(c)=1$ (cf.\ Foster's theorem
\cite{Foster}), is the discrete counterpart of the Gauss--Bonnet theorem and the compatibility condition for
the prescribed-curvature problem studied later.

\subsection{The affine map and equivalent descriptions}\label{subsec:descriptions}

The curvature admits a convenient matrix form. The linear relations are collected in the following matrix, which recurs throughout the paper.

\begin{definition}
\label{def:incidence}
	The \emph{unsigned incidence matrix} of $G$ is $A\in\mathbb R^{V\times E}$ with entries
	$A_{ie}=\mathbf 1_{\{i\in e\}}$, so that
	\begin{equation}\label{eq:incidence}
		(Ax)_i=\sum_{j\sim i}x_{ij},
		\qquad
		(A^{\top}f)_{ij}=f_i+f_j.
	\end{equation}
	Thus $A^{\top}$ sums endpoint values, unlike the signed incidence matrix.
\end{definition}

With this matrix the affine map
\begin{equation}\label{eq:Phi}
	\Phi(x)=\mathbf 1_V-\scalebox{1.2}{$\frac12$}\,A\,x,\qquad x\in\mathbb R^E.
\end{equation}
Then \eqref{eq:sum-form} reads
\begin{equation}\label{eq:p-Phi-r}
	p=\Phi(r).
\end{equation}

We recall the spanning-tree representation of resistance curvature.
\begin{proposition}\label{prop:tree-curvature}
	Let $\mu_c$ be the weighted spanning-tree distribution on the set $\mathcal T(G)$ of spanning trees of $G$,
	defined by
	\begin{equation}\label{eq:measure}
		\mu_c(T)=\frac{\prod_{e\in T}c_e}{\sum_{S\in\mathcal T(G)}\prod_{e\in S}c_e}.
	\end{equation}
	Then
	\begin{equation}\label{eq:p-expectation}
		p=\mathbb E_{\mu_c}\bigl[\Phi(\mathbf 1_T)\bigr],
	\end{equation}
	where $T$ is a random spanning tree distributed according to $\mu_c$ and $\mathbf 1_T\in\{0,1\}^E$ is its
	edge-indicator vector. In particular,
	\begin{equation}\label{eq:p-bounds-eq}
		1-\scalebox{1.2}{$\frac12$}\deg_G(i)\ \le\ p_i\ \le\ \scalebox{1.2}{$\frac12$},\qquad i\in V.
	\end{equation}
\end{proposition}
\begin{proof}
	By the spanning-tree representation of the relative resistance \cite{Devriendt},
	$r=\mathbb E_{\mu_c}[\mathbf 1_T]$. Since $\Phi$ is affine, it commutes with expectation:
	\[
	p=\Phi(r)=\Phi\bigl(\mathbb E_{\mu_c}[\mathbf 1_T]\bigr)=\mathbb E_{\mu_c}\bigl[\Phi(\mathbf 1_T)\bigr].
	\]
	For the bounds, note that $(A\mathbf 1_T)_i$ is the degree of $i$ in $T$, so
	$1\le(A\mathbf 1_T)_i\le\deg_G(i)$; taking expectations in \eqref{eq:p-expectation} yields
	\eqref{eq:p-bounds-eq}.
\end{proof}

The curvature also inherits a convex structure through the relative resistance. In the logarithmic conductance
variables $u_e=\ln c_e$, the log-partition function
\begin{equation}\label{eq:H}
	H(u)=\ln\sum_{T\in\mathcal T(G)}e^{\langle u,\mathbf 1_T\rangle}.
\end{equation}
As shown in \cite{ChenHuaRicciFoster}, $r=\nabla H(u)$, so
\begin{equation}\label{eq:p-gradient}
	p=\Phi\bigl(\nabla H(u)\bigr)=\mathbf 1_V-\scalebox{1.2}{$\frac12$}\,A\,\nabla H(u).
\end{equation}
This convex gradient structure is the backbone of the conformal curvature flow studied in the following
sections.

\section{Vertex conformal deformations}\label{sec:conformal}

Inspired by vertex scaling in discrete conformal geometry
\cite{LuoYamabe,BobenkoPinkallSpringborn} and the conformal
structure on weighted graphs introduced by Jakobson et al.\
\cite{Jakobson}, we consider the following conformal
deformation of positive conductances on $G$. Fix a
positive background conductance assignment $c^{0}=(c^{0}_{e})_{e\in E}$ on $G$.

The following is the vertex conformal deformation of conductances.
\begin{definition}\label{def:conformal}
	For a vertex function $f\in\mathbb R^{V}$, the \emph{conformally deformed} conductances are
	\begin{equation}\label{eq:conformal-deformation}
		c_{ij}(f)=c^{0}_{ij}\,e^{-\frac12(f_i+f_j)},\qquad (i,j)\in E.
	\end{equation}
	Two positive conductance assignments are \emph{vertex conformally equivalent} if one is obtained from the
	other by such a deformation. The \emph{conformal class} of $c^{0}$ is
	$[c^{0}]=\{c(f):f\in\mathbb R^{V}\}$.
\end{definition}

In logarithmic conductance variables $u=\ln c$,
\eqref{eq:conformal-deformation} becomes
\begin{equation}\label{eq:conformal-log}
	u(f)=u^{0}-\tfrac12 A^{\top}f,
\end{equation}
where $u^{0}=\ln c^{0}$ and $A$ is the unsigned incidence
matrix of Definition~\ref{def:incidence}. Thus $[c^{0}]$
is identified with the affine subspace
$u^{0}+\operatorname{Im}A^{\top}$.
Since
\[
c(f)=c(g)\quad\Longleftrightarrow\quad
f-g\in\ker A^{\top},
\]
the conformal class is parametrized by
$\mathbb R^{V}/\ker A^{\top}$.

\begin{remark}\label{rem:vertex-scaling}
	Writing $\ell_{ij}=c_{ij}^{-1}$ for the resistance of the edge, \eqref{eq:conformal-deformation} is
	equivalent to
	\[
	\ell_{ij}(f)=e^{\frac12(f_i+f_j)}\,\ell^{0}_{ij},
	\]
	the algebraic form of the classical vertex scaling of edge lengths on triangulated surfaces
	\cite{LuoYamabe, BobenkoPinkallSpringborn}. Unlike the classical setting, here every $f\in\mathbb R^{V}$
	defines a positive conductance assignment, with no triangle-inequality restriction.
\end{remark}

Since $\operatorname{Im}A^{\top}=(\ker A)^{\perp}$, two positive conductance assignments $c$ and $\tilde c$
are vertex conformally equivalent if and only if
\[
\prod_{e\in E}c_e^{\,z_e}=\prod_{e\in E}\tilde c_e^{\,z_e}
\qquad\text{for all }z\in\ker A.
\]

\begin{example}\label{ex:cross-ratio}
	Let $i,j,k,l$ be the four vertices of a quadrilateral in $G$. The cross-ratio
	\[
	Q_{ijkl}(c)=\frac{c_{ij}\,c_{kl}}{c_{jk}\,c_{li}}
	\]
	is invariant under vertex conformal deformations: indeed, by \eqref{eq:conformal-deformation},
	\[
	\frac{c_{ij}(f)\,c_{kl}(f)}{c_{jk}(f)\,c_{li}(f)}
	=\frac{c^{0}_{ij}\,c^{0}_{kl}}{c^{0}_{jk}\,c^{0}_{li}}.
	\]
\end{example}

Unlike the above conformal invariants, curvature generally varies within a conformal class.
Write $p(f):=p(c(f))$ and $r(f):=r(c(f))$. Since $c(f+z+t\mathbf 1_V)=e^{-t}c(f)$ for
$z\in\ker A^{\top}$ and $t\in\mathbb R$, the scaling invariance of curvature gives
\[
p(f+z+t\mathbf 1_V)=p(f).
\]
To characterize all curvature-preserving directions, we introduce a convex potential for the curvature map.

\subsection{Curvature potential and conformal rigidity}\label{subsec:structure}

Combining the curvature formula \eqref{eq:p-gradient} with the conformal
parametrization \eqref{eq:conformal-log}, the chain rule gives
\[
\nabla_f H(u(f))
=(D_f u(f))^\top\nabla_u H(u(f))
=-\scalebox{1.2}{$\frac12$} A\nabla_u H(u(f))
=p(f)-\mathbf 1_V.
\]
This motivates the potential
\begin{equation}\label{eq:F-H}
	F(f)=H(u(f))-H(u^{0})+\langle\mathbf 1_V,f\rangle,
\end{equation}
which satisfies $\nabla F(f)=p(f)$ and $F(0)=0$.

Write $\mu_f:=\mu_{c(f)}$ and $\mu_0:=\mu_{c^{0}}$.
Recall from \eqref{eq:measure} that
\[
\mu_0(T)=
\frac{e^{\langle u^{0},\mathbf 1_T\rangle}}
{\sum_{S\in\mathcal T(G)}e^{\langle u^{0},\mathbf 1_S\rangle}}.
\]
Substituting the definition of $H$ in \eqref{eq:H} and the conformal
parametrization \eqref{eq:conformal-log} into \eqref{eq:F-H}, we obtain
\[
\begin{aligned}
	F(f)
	&=\ln\frac{\sum_{T\in\mathcal T(G)}
		e^{\langle u^{0}-\frac12 A^{\top}f,\mathbf 1_T\rangle}}
	{\sum_{S\in\mathcal T(G)}
		e^{\langle u^{0},\mathbf 1_S\rangle}}
	+\langle\mathbf 1_V,f\rangle\\
	&=\ln\sum_{T\in\mathcal T(G)}
	\mu_0(T)e^{-\frac12\langle A\mathbf 1_T,f\rangle}
	+\langle\mathbf 1_V,f\rangle\\
	&=\ln\sum_{T\in\mathcal T(G)}
	\mu_0(T)e^{\langle\mathbf 1_V-\frac12 A\mathbf 1_T,f\rangle}.
\end{aligned}
\]
Recalling the affine map $\Phi(x)=\mathbf 1_V-\scalebox{1.2}{$\frac12$} Ax$
defined in \eqref{eq:Phi}, we arrive at the following representation
of the curvature potential.

\begin{definition}\label{def:F}
	The \emph{curvature potential} associated with the background
	conductance $c^{0}$ is the function $F:\mathbb R^{V}\to\mathbb R$
	defined by
	\begin{equation}\label{eq:F}
		F(f)=\ln\sum_{T\in\mathcal T(G)}
		\mu_0(T)e^{\langle\Phi(\mathbf 1_T),f\rangle}
		=\ln\mathbb E_{\mu_0}
		\Bigl[e^{\langle\Phi(\mathbf 1_T),f\rangle}\Bigr].
	\end{equation}
\end{definition}

By \eqref{eq:conformal-log}, the spanning-tree measure at $c(f)$
can be expressed as
\begin{equation}\label{eq:mu-f}
	\mu_f(T)
	=\frac{\mu_0(T)e^{\langle\Phi(\mathbf 1_T),f\rangle}}
	{\sum_{S\in\mathcal T(G)}
		\mu_0(S)e^{\langle\Phi(\mathbf 1_S),f\rangle}}
	=\mu_0(T)e^{\langle\Phi(\mathbf 1_T),f\rangle-F(f)}.
\end{equation}

The next is the convexity of the potential.
\begin{proposition}\label{prop:F-convex}
	The potential $F$ is smooth and convex, with $\nabla F(f)=p(f)$. Its Hessian is the covariance matrix of the
	tree curvature $\Phi(\mathbf 1_T)$ under $\mu_f$:
	\begin{equation}\label{eq:Hessian-F}
		\nabla^{2}F(f)=\operatorname{Cov}_{\mu_f}\bigl(\Phi(\mathbf 1_T)\bigr)\succeq0.
	\end{equation}
\end{proposition}
\begin{proof}
	Differentiating \eqref{eq:F},
	\[
	\nabla F(f)
	=\frac{\sum_T\mu_0(T)\,e^{\langle\Phi(\mathbf 1_T),f\rangle}\,\Phi(\mathbf 1_T)}
	{\sum_T\mu_0(T)\,e^{\langle\Phi(\mathbf 1_T),f\rangle}}
	=\mathbb E_{\mu_f}\bigl[\Phi(\mathbf 1_T)\bigr]=p(f),
	\]
	using \eqref{eq:p-expectation}. A second differentiation, using
	$\nabla_f\log\mu_f(T)=\Phi(\mathbf 1_T)-\nabla F(f)$ from \eqref{eq:mu-f}, gives
	\[
	\begin{aligned}
		\nabla^{2}F(f)
		&=\nabla_f\,\mathbb E_{\mu_f}\bigl[\Phi(\mathbf 1_T)\bigr]
		=\mathbb E_{\mu_f}\Bigl[\Phi(\mathbf 1_T)\bigl(\Phi(\mathbf 1_T)-\nabla F(f)\bigr)^{\top}\Bigr]\\
		&=\mathbb E_{\mu_f}\bigl[\Phi(\mathbf 1_T)\Phi(\mathbf 1_T)^{\top}\bigr]
		-\mathbb E_{\mu_f}\bigl[\Phi(\mathbf 1_T)\bigr]\mathbb E_{\mu_f}\bigl[\Phi(\mathbf 1_T)\bigr]^{\top}
		=\operatorname{Cov}_{\mu_f}\bigl(\Phi(\mathbf 1_T)\bigr),
	\end{aligned}
	\]
	which is positive semidefinite.
\end{proof}

The following is the strict convexity property.
\begin{theorem}
	\label{thm:strict-convexity}
	Let
	\begin{equation}\label{eq:N}
		N=\Bigl\{v\in\mathbb R^{V}:
		\ \bigl\langle\mathbf 1_T-\mathbf 1_S,A^{\top}v\bigr\rangle=0
		\ \text{for all }T,S\in\mathcal T(G)\Bigr\}.
	\end{equation}
	Then $\ker\nabla^{2}F(f)=N$ for every $f\in\mathbb R^{V}$,
	and $F$ is strictly convex on $N^{\perp}$.
	Moreover,
	\begin{equation}\label{eq:curvature-invariance}
		p(f)=p(g)
		\quad\Longleftrightarrow\quad f-g\in N.
	\end{equation}
	In particular, $p$ is injective on $N^{\perp}$.
\end{theorem}

\begin{proof}
	By \eqref{eq:Hessian-F},
	\[
	v^{\top}\nabla^{2}F(f)v
	=\operatorname{Var}_{\mu_f}
	\bigl(\langle\Phi(\mathbf 1_T),v\rangle\bigr).
	\]
	Since $\mu_f(T)>0$ for every spanning tree $T$,
	$v\in\ker\nabla^{2}F(f)$ if and only if
	$\langle\Phi(\mathbf 1_T),v\rangle$ is constant over
	all spanning trees. Using
	\[
	\Phi(\mathbf 1_T)-\Phi(\mathbf 1_S)
	=-\tfrac12 A(\mathbf 1_T-\mathbf 1_S),
	\]
	this is equivalent to
	\[
	\langle\mathbf 1_T-\mathbf 1_S,A^{\top}v\rangle=0
	\qquad\text{for all }T,S\in\mathcal T(G).
	\]
	Hence $\ker\nabla^{2}F(f)=N$, and the Hessian is positive
	definite on $N^{\perp}$, which yields strict convexity.
	
	Since $Dp(f)=\nabla^{2}F(f)$, we have
	\[
	p(g)-p(f)
	=\int_0^1\nabla^{2}F(f+s(g-f))(g-f)\,ds.
	\]
	If $g-f\in N$, the integrand vanishes, so $p(g)=p(f)$.
	Conversely, if $p(g)=p(f)$, then
	\[
	0=\int_0^1 (g-f)^{\top}
	\nabla^{2}F(f+s(g-f))(g-f)\,ds.
	\]
	By the positive semidefiniteness of the Hessian,
	the integrand is nonnegative and continuous,
	which implies $g-f\in N$.
	This proves \eqref{eq:curvature-invariance}.
	The injectivity of $p$ on $N^{\perp}$ follows immediately.
\end{proof}
\begin{corollary}\label{cor:N-perp-tree}
	$N^\perp=\{0\}$ if and only if $G$ is a tree.
\end{corollary}

\begin{proof}
	If $G$ is a tree, then $\mathcal T(G)=\{G\}$.
	It follows from \eqref{eq:N} that $N=\mathbb R^V$,
	and hence $N^\perp=\{0\}$.
	
	Conversely, suppose that $G$ is not a tree.
	Choose a spanning tree $T$ and an edge $e\notin T$.
	Let $e'\ne e$ be an edge of the unique cycle in $T+e$.
	Then $T'=T+e-e'$ is another spanning tree.
	By \eqref{eq:N}, $N^{\perp}=\operatorname{span}\{A(\mathbf 1_T-\mathbf 1_S):T,S\in\mathcal T(G)\}$, and
	in particular $A(\mathbf 1_{T'}-\mathbf 1_{T})\in N^\perp$.
	Since $G$ is simple, there exists a vertex $i$ incident
	to $e$ but not to $e'$. By the definition of $A$,
	$
	\bigl(A(\mathbf 1_{T'}-\mathbf 1_T)\bigr)_i=1.
	$
	Hence $N^\perp$ contains a nonzero vector, and thus
	$N^\perp\ne\{0\}$.
\end{proof}
The subspace $N$ depends only on the underlying graph and
characterizes precisely the directions of curvature invariance.
In particular,
\[
\ker A^{\top}+\operatorname{span}\{\mathbf 1_V\}
\subseteq N,
\]
corresponding to the invariance under equivalent conformal
factors and uniform scaling, respectively.

We next identify $N$ explicitly for biconnected graphs.
Recall that a graph $G$ is \emph{biconnected}
($2$-vertex-connected) if $G-v$ is connected for every
$v\in V$.

\begin{lemma}
	\label{lem:exchange}
	If $G$ is biconnected, then the differences
	$\{\mathbf 1_T-\mathbf 1_S:T,S\in\mathcal T(G)\}$
	span the hyperplane
	$\{x\in\mathbb R^{E}:\textstyle\sum_e x_e=0\}$.
\end{lemma}

\begin{proof}
	Since every spanning tree has $|V|-1$ edges,
	all such differences lie in the stated hyperplane.
	For distinct edges $e,f$, Whitney's theorem
	\cite{Whitney} yields a cycle $C$ containing both.
	Extend the path $C\setminus\{e\}$ to a spanning tree
	$T$. Then $T':=T+e-f$ is a spanning tree with
	\[
	\mathbf 1_{T'}-\mathbf 1_T=\mathbf 1_e-\mathbf 1_f.
	\]
	As the vectors $\mathbf 1_e-\mathbf 1_f$ span the
	hyperplane, the assertion follows.
\end{proof}

We characterize the kernel of the Hessian on biconnected graphs.
\begin{proposition}
	\label{prop:biconnected}
	Let $G$ be biconnected. If $G$ is non-bipartite, then
	\[
	N=\operatorname{span}\{\mathbf 1_V\},
	\]
	whereas if $G$ is bipartite with bipartition
	$V=B\sqcup W$, then
	\[
	N=\operatorname{span}\{\mathbf 1_B,\mathbf 1_W\}.
	\]
\end{proposition}

\begin{proof}
	By \eqref{eq:N} and Lemma~\ref{lem:exchange},
	\[
	v\in N
	\quad\Longleftrightarrow\quad
	A^{\top}v\in\operatorname{span}\{\mathbf 1_E\}.
	\]
	Equivalently, there exists $a\in\mathbb R$ such that
	\[
	v_i+v_j=a\qquad\text{for every }(i,j)\in E.
	\]
	Thus the values of $v$ alternate along every path.
	
	If $G$ is non-bipartite, the presence of an odd cycle
	forces $v_i=\scalebox{1.2}{$\frac{a}{2}$}$ on that cycle, and hence on all of $V$
	by connectivity. Therefore
	$N=\operatorname{span}\{\mathbf 1_V\}$.
	
	If $G$ is bipartite, connectivity implies that $v$
	is constant on each part of the bipartition.
	Conversely, every such vector has constant endpoint
	sums. Hence
	$N=\operatorname{span}\{\mathbf 1_B,\mathbf 1_W\}$.
\end{proof}

We prove the conformal rigidity in the following corollary.
\begin{corollary}
\label{thm:rigidity}
	Let $G$ be biconnected, and let $c,\tilde c$ be
	vertex conformally equivalent conductance assignments.
	Then
	\[
	p(c)=p(\tilde c)
	\quad\Longleftrightarrow\quad
	\tilde c=\lambda c
	\quad\text{for some }\lambda>0.
	\]
\end{corollary}

\begin{proof}
	Write $\tilde c=c(f)$ with $c$ as background.
	If $p(c)=p(\tilde c)$, then $p(f)=p(0)$, and
	Theorem~\ref{thm:strict-convexity} gives $f\in N$.
	By Proposition~\ref{prop:biconnected},
	$f_i+f_j=a$ for some constant $a$ and every
	$(i,j)\in E$. Therefore
	\[
	\tilde c_{ij}=c_{ij}e^{-\frac{a}{2}},
	\]
	so $\tilde c=\lambda c$ with $\lambda=e^{-a/2}$.
	The converse follows from the invariance of curvature
	under uniform scaling.
\end{proof}

We give an example that same curvature vector can be realized by different conformal classes.
\begin{example}\label{ex:no-rigidity}
	Let $G$ be the $4$-cycle with vertices $a,b,c,d$, and consider the two weightings
	$c$ (left) and $\tilde c$ (right):
	
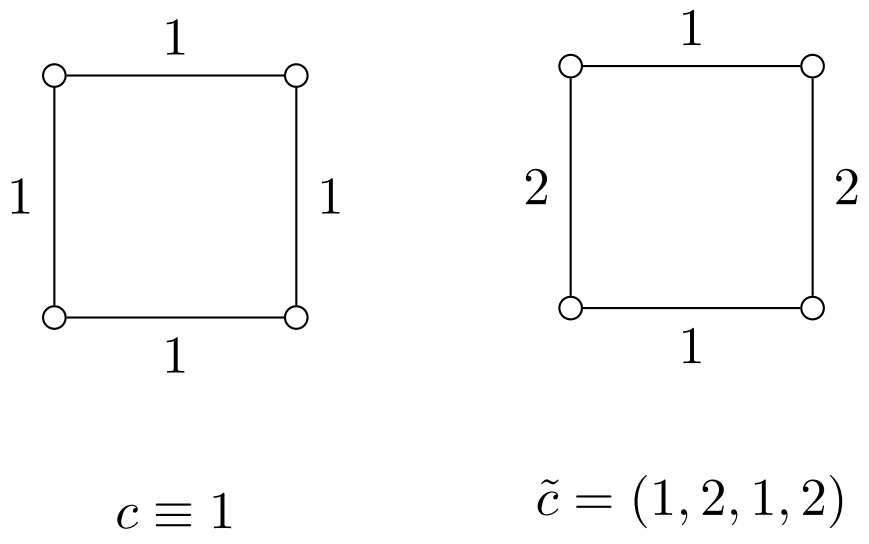
\begin{center}
		\begin{tikzpicture}[scale=1.6, every node/.style={font=\small}, every label/.style={font=\small}]
			\node[circle,draw,inner sep=1.5pt] (a) at (0,1) {};
			\node[circle,draw,inner sep=1.5pt] (b) at (1,1) {};
			\node[circle,draw,inner sep=1.5pt] (c) at (1,0) {};
			\node[circle,draw,inner sep=1.5pt] (d) at (0,0) {};
			\draw (a) -- node[above]{$1$} (b);
			\draw (b) -- node[right]{$1$} (c);
			\draw (c) -- node[below]{$1$} (d);
			\draw (d) -- node[left]{$1$} (a);
			\node at (0.5,-0.8) {$c\equiv1$};
		\end{tikzpicture}
		\qquad
		\begin{tikzpicture}[scale=1.6, every node/.style={font=\small}, every label/.style={font=\small}]
			\node[circle,draw,inner sep=1.5pt] (a) at (0,1) {};
			\node[circle,draw,inner sep=1.5pt] (b) at (1,1) {};
			\node[circle,draw,inner sep=1.5pt] (c) at (1,0) {};
			\node[circle,draw,inner sep=1.5pt] (d) at (0,0) {};
			\draw (a) -- node[above]{$1$} (b);
			\draw (b) -- node[right]{$2$} (c);
			\draw (c) -- node[below]{$1$} (d);
			\draw (d) -- node[left]{$2$} (a);
			\node at (0.5,-0.8) {$\tilde c=(1,2,1,2)$};
		\end{tikzpicture}
	\end{center}
	Both weightings give curvature \scalebox{1.2}{$\frac14$} at all four vertices, so $p(c)=p(\tilde c)$, although $c$ and
	$\tilde c$ are not conformally equivalent, their cross-ratio $Q_{abcd}$ being $1$ and \scalebox{1.2}{$\frac14$} respectively.
\end{example}

\section{The prescribed conformal curvature flow}\label{sec:flow}

Fix a background conductance assignment $c^{0}$ and a prescribed
curvature vector $P\in\mathbb R^{V}$. We seek to deform the conductances
within the conformal class $[c^{0}]$ so as to drive the resistance
curvature toward $P$.

We introduce the prescribed conformal curvature flow.
\begin{definition}
\label{def:flow}
	The \emph{prescribed conformal curvature flow} with initial value
	$f^{0}\in\mathbb R^{V}$ is defined by
	\begin{equation}\label{eq:flow}
		\begin{cases}
			\dot f_i=P_i-p_i(f), & i\in V,\ t>0,\\[2pt]
			f_i(0)=f_i^{0}, & i\in V,
		\end{cases}
	\end{equation}
	where the conductances evolve according to the vertex conformal
	deformation \eqref{eq:conformal-deformation},
	\begin{equation}\label{eq:flow-conformal}
		c_{ij}(t)=c_{ij}(f(t))
		=c_{ij}^{0}e^{-\frac12(f_i(t)+f_j(t))},
		\qquad (i,j)\in E,
	\end{equation}
	and $p(f):=p(c(f))$ is the resistance curvature
	of the corresponding conductances.
\end{definition}

By \eqref{eq:flow-conformal}, the conductances remain positive
and within the conformal class $[c^{0}]$ along the flow. 
To derive the induced conductance flow, we differentiate the
logarithmic conformal parametrization \eqref{eq:conformal-log}
with respect to $t$ and use the flow equation \eqref{eq:flow}
to obtain
\begin{equation}\label{eq:flow-log}
	\dot u
	=-\scalebox{1.2}{$\frac12$}A^{\top}\dot f
	=-\scalebox{1.2}{$\frac12$}A^{\top}(P-p)
	=\scalebox{1.2}{$\frac12$}A^{\top}(p-P).
\end{equation}
By the incidence identity \eqref{eq:incidence}, this gives
\begin{equation}\label{eq:flow-edge}
	\dot u_e
	=\scalebox{1.2}{$\frac12$}
	\bigl((p_i-P_i)+(p_j-P_j)\bigr),
	\qquad e=(i,j)\in E.
\end{equation}
Since $u_e=\ln c_e$, the induced conductance flow takes the form
\begin{equation}\label{eq:flow-conductance}
	\dot c_{ij}
	=c_{ij}\dot u_{ij}
	=\scalebox{1.2}{$\frac12$}c_{ij}
	\bigl((p_i-P_i)+(p_j-P_j)\bigr).
\end{equation}

The global well-posedness is proven in the following.
\begin{proposition}\label{prop:existence}
	For every $P\in\mathbb R^{V}$ and every initial value
	$f^{0}\in\mathbb R^{V}$, the flow \eqref{eq:flow}
	admits a unique global solution
	$f\in C^{1}\bigl([0,\infty),\mathbb R^{V}\bigr)$.
\end{proposition}
\begin{proof}
	By Proposition~\ref{prop:F-convex}, the curvature map
	$f\mapsto p(f)$ is smooth, and the curvature bounds
	\eqref{eq:p-bounds-eq} imply that it is uniformly bounded.
	Hence the vector field $P-p(f)$ is smooth and bounded.
	The Picard--Lindel\"of theorem yields a unique local
	solution, which extends to all $t\geq0$ by boundedness
	of the vector field.
\end{proof}

\subsection{The convex gradient-flow structure}\label{subsec:gradient}

Recall that the curvature potential $F$ satisfies $\nabla F(f)=p(f)$
by \eqref{eq:F-H}. To incorporate the prescribed
curvature $P$, we introduce the energy functional
\begin{equation}\label{eq:barF}
	\bar F(f)=F(f)-\langle P,f\rangle.
\end{equation}
It follows by Proposition~\ref{prop:F-convex} that
\begin{equation}\label{eq:barF-gradient-hessian}
	\nabla\bar F(f)=p(f)-P,
	\qquad
	\nabla^{2}\bar F(f)=\nabla^{2}F(f)\succeq0.
\end{equation}
Consequently, the prescribed conformal curvature flow \eqref{eq:flow}
is precisely the negative gradient flow of the convex functional
$\bar F$:
\begin{equation}\label{eq:gradient-flow}
	\begin{cases}
		\dot f(t)=-\nabla\bar F(f(t)), & t>0,\\[2pt]
		f(0)=f^{0}.
	\end{cases}
\end{equation}

The gradient-flow structure immediately gives the energy dissipation
identity
\begin{equation}\label{eq:energy-dissipation}
	\begin{aligned}
		\frac{d}{dt}\bar F(f(t))
		&=\langle\nabla\bar F(f(t)),\dot f(t)\rangle\\
		&=-\|\nabla\bar F(f(t))\|^{2}\\
		&=-\|p(f(t))-P\|^{2}\le0.
	\end{aligned}
\end{equation}
Moreover, the convexity of $\bar F$ yields a Lyapunov function
that directly measures the curvature discrepancy.

\begin{proposition}
\label{prop:lyapunov}
	The squared curvature discrepancy
	\[
	L(f)=\|p(f)-P\|^{2}
	\]
	is a Lyapunov function for the flow \eqref{eq:flow}.
\end{proposition}
\begin{proof}
	Let $q(t)=p(f(t))-P$. By the gradient-flow equation
	\eqref{eq:gradient-flow},
	\[
	\dot q
	=\nabla^{2}F(f)\dot f
	=-\nabla^{2}F(f)q.
	\]
	Consequently,
	\[
	\frac{d}{dt}L(f(t))
	=2\langle q,\dot q\rangle
	=-2q^{\top}\nabla^{2}F(f)q\le0,
	\]
	where the inequality follows from the positive semidefiniteness
	of $\nabla^{2}F(f)$ established in
	Proposition~\ref{prop:F-convex}.
\end{proof}

\section{Attainability and convergence}\label{sec:convergence}

We characterize the attainable curvatures within a fixed conformal class
and establish exponential convergence of the prescribed conformal
curvature flow for attainable targets. We also determine the limiting
curvature for arbitrary prescribed targets.

\subsection{Characterization of attainable curvatures}\label{subsec:attainability}

\begin{definition}\label{def:C}
	The \emph{resistance curvature polytope} of $G$ is
	\begin{equation}\label{eq:C}
		C(G)=\operatorname{conv}
		\{\Phi(\mathbf 1_T):T\in\mathcal T(G)\}
		\subseteq\mathbb R^V.
	\end{equation}
\end{definition}

By the spanning-tree representation \eqref{eq:p-expectation} and
$\mu_f(T)>0$ for every $T\in\mathcal T(G)$, we have
\begin{equation}\label{eq:p-in-ri}
	p(f)=\sum_{T\in\mathcal T(G)}\mu_f(T)\Phi(\mathbf 1_T)
	\in\operatorname{ri}C(G),\qquad f\in\mathbb R^{V}.
\end{equation}
Indeed, if $p(f)$ belonged to a proper supporting face
of $C(G)$, the positivity of all coefficients in \eqref{eq:p-in-ri}
would force every $\Phi(\mathbf 1_T)$ to lie in that face,
contradicting \eqref{eq:C}.

Moreover, by the definition of $N$ in \eqref{eq:N} and the affine
map $\Phi$ in \eqref{eq:Phi},
\begin{equation}\label{eq:curvature-direction}
	N^{\perp}=\operatorname{span}\bigl\{\Phi(\mathbf 1_T)-\Phi(\mathbf 1_S):
	T,S\in\mathcal T(G)\bigr\}.
\end{equation}
In particular, by \eqref{eq:C}, the affine hull of
$C(G)$ is given by
\begin{equation}\label{eq:aff-C}
    \operatorname{aff}C(G)=P+N^\perp,
    \qquad \forall P\in C(G).
\end{equation}

To show that every point of $\operatorname{ri}C(G)$ is attainable, we first
study the energy $\bar F$ defined in \eqref{eq:barF}, and prove the estimate via recession function.

\begin{proposition}
\label{prop:recession}
	Let $P\in\mathbb R^{V}$ and set
	$\displaystyle\mu_{\min}:=\min_{T\in\mathcal T(G)}\mu_0(T)>0$. Define the recession function as
	\begin{equation}\label{eq:energy-support}
		M_P(f):=\max_{Q\in C(G)}\langle Q-P,f\rangle.
	\end{equation}
	Then the energy $\bar F$ satisfies
	\begin{equation}\label{eq:energy-bounds}
		M_P(f)+\ln\mu_{\min}\le\bar F(f)\le M_P(f),
		\qquad f\in\mathbb R^{V}.
	\end{equation}
	In particular, for every $v\in\mathbb R^{V}$,
	\begin{equation}\label{eq:recession}
		\lim_{t\to+\infty}\frac{\bar F(tv)}{t}
		=\max_{Q\in C(G)}\langle Q-P,v\rangle.
	\end{equation}
\end{proposition}
\begin{proof}
	By the definitions of $F$ and $\bar F$ in \eqref{eq:F} and \eqref{eq:barF},
	\begin{equation}\label{eq:energy-tree}
		\begin{aligned}
			\bar F(f)
			&=\ln\sum_{T\in\mathcal T(G)}\mu_0(T)
			e^{-\frac12\langle A\mathbf 1_T,f\rangle}
			+\langle\mathbf 1_V-P,f\rangle\\
			&=\ln\sum_{T\in\mathcal T(G)}\mu_0(T)
			e^{\langle\Phi(\mathbf 1_T)-P,f\rangle}.
		\end{aligned}
	\end{equation}
	Since $C(G)$ is the convex hull of the tree curvature vectors,
	$
	M_P(f)=\max_{T\in\mathcal T(G)}\langle\Phi(\mathbf 1_T)-P,f\rangle.
	$
	Using $\sum_T\mu_0(T)=1$ in \eqref{eq:energy-tree}, we obtain
	\[
	\mu_{\min}e^{M_P(f)}\le e^{\bar F(f)}\le e^{M_P(f)},
	\]
	which gives \eqref{eq:energy-bounds}. Since $M_P(tv)=tM_P(v)$ for $t>0$, we obtain
	\[
	M_P(v)+\frac{\ln\mu_{\min}}{t}
	\le\frac{\bar F(tv)}{t}\le M_P(v).
	\]
	Letting $t\to+\infty$ proves \eqref{eq:recession}.
\end{proof}

The coercivity is proven in the following.
\begin{theorem}\label{thm:coercivity}
	Let $P\in\mathbb R^{V}$ and let $\bar F$ be the energy defined in \eqref{eq:barF}.
	\begin{enumerate}
		\item[(i)] The energy $\bar F$ is bounded from below on
		$\mathbb R^{V}$ if and only if $P\in C(G)$.
		\item[(ii)] If $P\in C(G)$, then $\bar F$ is invariant under
		translations along $N$, that is,
		\begin{equation}\label{eq:energy-invariance}
			\bar F(f+z)=\bar F(f),\qquad f\in\mathbb R^{V},\quad z\in N.
		\end{equation}
		\item[(iii)] If $P\in\operatorname{ri}C(G)$, then there exists
		$\delta>0$ such that
		\begin{equation}\label{eq:coercive-bound}
			\bar F(f)\ge\delta\|f\|+\ln\mu_{\min},
			\qquad f\in N^{\perp},
		\end{equation}
		where $\mu_{\min}$ is defined in Proposition~\ref{prop:recession}.
		In particular, $\bar F|_{N^{\perp}}$ is coercive on $N^{\perp}$.
	\end{enumerate}
\end{theorem}
\begin{proof}
	\emph{(i).} If $P\in C(G)$, then $M_P(f)\ge0$ for every $f\in\mathbb R^{V}$.
	The energy bound \eqref{eq:energy-bounds} gives $\bar F(f)\ge\ln\mu_{\min}$.
	Conversely, if $P\notin C(G)$, the strict separation theorem gives
	$v\in\mathbb R^{V}$ such that
	\[
	\max_{Q\in C(G)}\langle Q-P,v\rangle<0.
	\]
	By the recession formula \eqref{eq:recession}, $\bar F(tv)\to-\infty$
	as $t\to+\infty$.
	
	\emph{(ii).} Suppose that $P\in C(G)$.
	For any $Q,Q'\in C(G)$, it follows from \eqref{eq:aff-C}
	that $Q\in\operatorname{aff}C(G)=Q'+N^\perp$.
	Hence,
	\[
	Q-Q'\in N^\perp.
	\]
	Since $p(f)\in\operatorname{ri}C(G)$ by \eqref{eq:p-in-ri},
	taking $Q=p(f)$ and $Q'=P$ gives
	\begin{equation}\label{eq:energy-gradient-normal}
		\nabla\bar F(f)=p(f)-P\in N^{\perp},
		\qquad f\in\mathbb R^{V}.
	\end{equation}
	Hence, for every $z\in N$,
	\[
	\bar F(f+z)-\bar F(f)
	=\int_0^1\langle\nabla\bar F(f+sz),z\rangle\,ds=0.
	\]
	Thus $\bar F$ is constant along the directions of $N$.
	
	\emph{(iii).} If $N^{\perp}=\{0\}$, the assertion is trivial.
	Assume that $N^{\perp}\neq\{0\}$ and let
	$P\in\operatorname{ri}C(G)$.
	For any $v\in N^{\perp}\setminus\{0\}$, the linear functional
	$Q\mapsto\langle Q,v\rangle$ is nonconstant on $C(G)$,
	since otherwise
	\[
	\langle\Phi(\mathbf 1_T)-\Phi(\mathbf 1_S),v\rangle=0,
	\qquad T,S\in\mathcal T(G),
	\]
	which implies $v\in N\cap N^{\perp}=\{0\}$ by the
	characterization of $N^{\perp}$ in \eqref{eq:curvature-direction}.
	Since $P\in\operatorname{ri}C(G)$ and a nonconstant linear
	functional cannot attain its maximum in $\operatorname{ri}C(G)$,
	we have
	\[
	\max_{Q\in C(G)}\langle Q-P,v\rangle>0,
	\qquad v\in N^{\perp}\setminus\{0\}.
	\]
	By continuity and compactness of the unit sphere in
	$N^{\perp}$, it follows that
	\begin{equation}\label{eq:coercivity-delta}
		\delta:=
		\min_{\substack{v\in N^{\perp}\\ \|v\|=1}}
		\max_{Q\in C(G)}\langle Q-P,v\rangle>0.
	\end{equation}
	Consequently, for every $f\in N^{\perp}$,
	\begin{equation}\label{eq:coercivity-estimate}
		\bar F(f)
		\ge \max_{Q\in C(G)}\langle Q-P,f\rangle+\ln\mu_{\min}
		\ge \delta\|f\|+\ln\mu_{\min}.
	\end{equation}
	Thus $\bar F|_{N^{\perp}}$ is coercive.
\end{proof}

We solve the prescribed curvature problem in a conformal class.
\begin{theorem}
\label{thm:attainability}
	For every positive background conductance assignment $c^{0}$ on $G$,
	\begin{equation}\label{eq:attainable}
		p([c^{0}])=\operatorname{ri}C(G).
	\end{equation}
	Moreover, for every $P\in\operatorname{ri}C(G)$, there exists a unique
	$f^{*}\in N^{\perp}$ such that $p(f^{*})=P$. The set of all conformal
	factors realizing $P$ is given by
	\begin{equation}\label{eq:prescribed-curvature-fiber}
		p(f)=P
		\quad\Longleftrightarrow\quad
		f-f^*\in N.
	\end{equation}
\end{theorem}
\begin{proof}
	The inclusion $p([c^{0}])\subseteq\operatorname{ri}C(G)$ follows from
	\eqref{eq:p-in-ri}. Conversely, let $P\in\operatorname{ri}C(G)$.
	By Theorem~\ref{thm:strict-convexity} and Theorem~\ref{thm:coercivity}(iii),
	$\bar F|_{N^{\perp}}$ is strictly convex and coercive. It thus admits a unique minimizer
	\begin{equation}\label{eq:energy-minimizer}
		f^{*}=\operatorname*{arg\,min}_{f\in N^{\perp}}\bar F(f).
	\end{equation}
	By \eqref{eq:energy-minimizer}, for every $v\in N^{\perp}$,
	\[
	\left.\frac{d}{dt}\bar F(f^{*}+tv)\right|_{t=0}
	=\langle\nabla\bar F(f^{*}),v\rangle=0.
	\]
	Hence
	\[
	\nabla\bar F(f^{*})\in(N^{\perp})^{\perp}=N.
	\]
	Since $P\in\operatorname{ri}C(G)\subseteq C(G)$,
	\eqref{eq:energy-gradient-normal} also gives $\nabla\bar F(f^*)\in N^\perp$.
	Thus $\nabla\bar F(f^*)\in N\cap N^\perp=\{0\}$,
	and \eqref{eq:barF-gradient-hessian} yields $p(f^*)=P$.
	
	Finally, the curvature invariance
	\eqref{eq:curvature-invariance} gives
	\[
	p(f)=p(f^{*})\quad\Longleftrightarrow\quad f-f^{*}\in N,
	\]
	which proves \eqref{eq:prescribed-curvature-fiber}.
\end{proof}

\begin{remark}
\label{rem:birch}
	The identity \eqref{eq:attainable} can also be viewed as
	an instance of Birch's theorem for finite exponential
	families \cite{Birch,WainwrightJordan}, with sufficient
	statistic $\Phi(\mathbf 1_T)$; see also \cite{Devriendt}
	for its application to relative resistances.
\end{remark}

\subsection{Convergence of the curvature flow}\label{subsec:longtime}

We now establish the exponential convergence of the
gradient flow \eqref{eq:gradient-flow} to the unique
minimizer $f^*$ of $\bar F$ on $N^\perp$ for every
target curvature $P\in\operatorname{ri}C(G)$.

\begin{theorem}
\label{thm:interior}
	Let $P\in\operatorname{ri}C(G)$ and let $f(t)$ be the solution of
	\eqref{eq:flow} with initial value $f^{0}\in N^{\perp}$.
	Then $f(t)$ converges exponentially to the unique $f^{*}\in N^{\perp}$
	satisfying $p(f^{*})=P$. More precisely, there exists a constant
	$\lambda>0$ such that
	\begin{equation}\label{eq:exponential-convergence}
		\|f(t)-f^{*}\|\le e^{-\lambda t}\|f^{0}-f^{*}\|,
		\qquad t\ge0.
	\end{equation}
\end{theorem}
\begin{proof}
	The case $N^{\perp}=\{0\}$ is immediate.
	Assume that $N^{\perp}\neq\{0\}$.
	By \eqref{eq:energy-gradient-normal} and the gradient-flow equation
	\eqref{eq:gradient-flow}, we have
	\[
	\dot f(t)=-\nabla\bar F(f(t))\in N^{\perp}.
	\]
	Since $f^{0}\in N^{\perp}$, it follows that $f(t)\in N^{\perp}$
	for all $t\ge0$.
	
	The energy dissipation identity \eqref{eq:energy-dissipation}
	implies that the trajectory lies in the sublevel set
	\begin{equation}\label{eq:energy-sublevel}
		\bigSigma:=\{f\in N^{\perp}:\bar F(f)\le\bar F(f^{0})\}.
	\end{equation}
	By Theorem~\ref{thm:strict-convexity} and
	\eqref{eq:barF-gradient-hessian}, $\nabla^2\bar F(f)$ is
	positive definite on $N^\perp$, and hence $\bar F$ is
	strictly convex on $N^\perp$.
	Together with the coercivity estimate \eqref{eq:coercive-bound},
	this ensures the existence of the unique minimizer
	\[
	f^*=\operatorname*{arg\,min}_{f\in N^\perp}\bar F(f)
	\]
	as in \eqref{eq:energy-minimizer}.
	By the coercivity estimate \eqref{eq:coercive-bound}
	and the continuity and convexity of $\bar F$,
	$\bigSigma$ is a compact convex set, with $f^*\in\bigSigma$.
	By continuity of the Hessian, we obtain
	\begin{equation}\label{eq:uniform-hessian-lower}
		v^\top\nabla^2\bar F(f)v\ge\lambda\|v\|^2,
		\qquad f\in\bigSigma,\quad v\in N^\perp,
	\end{equation}
	where
	\[
	\lambda=
	\min_{\substack{f\in\bigSigma\\ v\in N^\perp,\ \|v\|=1}}
	v^\top\nabla^2\bar F(f)v>0.
	\]
	
	Set $h(t)=f(t)-f^*\in N^\perp$. By convexity of $\bigSigma$,
	we have $f^*+\theta h(t)\in\bigSigma$ for every
	$\theta\in[0,1]$.
	Since $\nabla\bar F(f^*)=0$, it follows from
	\eqref{eq:gradient-flow} and \eqref{eq:uniform-hessian-lower}
	that
	\begin{equation}\label{eq:distance-dissipation}
		\begin{aligned}
			\frac{d}{dt}\left(\frac12\|h(t)\|^2\right)
			&=-\langle h(t),\nabla\bar F(f(t))
			-\nabla\bar F(f^*)\rangle\\
			&=-\int_0^1 h(t)^\top
			\nabla^2\bar F(f^*+\theta h(t))h(t)\,d\theta\\
			&\le-\lambda\|h(t)\|^2.
		\end{aligned}
	\end{equation}
	By Gr\"onwall's inequality,
	\[
	\|h(t)\|^2\le e^{-2\lambda t}\|h(0)\|^2,
	\qquad t\ge0,
	\]
	which proves \eqref{eq:exponential-convergence}.
\end{proof}

\begin{corollary}\label{cor:sum-zero}
	Let $G$ be biconnected and non-bipartite, and let
	$P\in\operatorname{ri}C(G)$.
	If $\sum_{i\in V}f_i^0=0$, then the flow \eqref{eq:flow}
	converges exponentially to the unique solution
	$f^*\in\mathbb R^V$ satisfying $p(f^*)=P$ and
	$\sum_{i\in V}f_i^*=0$. More precisely, there exists
	$\lambda>0$ such that
	\[
	\|f(t)-f^*\|\le e^{-\lambda t}\|f^0-f^*\|,
	\qquad t\ge0.
	\]
\end{corollary}
\begin{proof}
	By Proposition~\ref{prop:biconnected}, we have
	$N=\operatorname{span}\{\mathbf 1_V\}$, the initial condition $\sum_{i\in V}f_i^{0}=0$ implies
	$f^{0}\in N^{\perp}$. By \eqref{eq:energy-gradient-normal}
	and the gradient-flow equation \eqref{eq:gradient-flow},
	\[
	\dot f(t)=-\nabla\bar F(f(t))\in N^{\perp},
	\]
	so $f(t)\in N^{\perp}$ for all $t\ge0$.
	The existence and uniqueness of $f^{*}$ follow from
	Theorem~\ref{thm:attainability}, and the exponential
	convergence follows from \eqref{eq:exponential-convergence}
	in Theorem~\ref{thm:interior}.
\end{proof}

For targets outside the relative interior of $C(G)$, there is no finite
conformal factor realizing the prescribed curvature. Nevertheless, the
flow has a well-defined limiting curvature for every $P\in\mathbb R^{V}$.

\begin{theorem}
\label{thm:projection}
	Let $P\in\mathbb R^{V}$ and $f^{0}\in\mathbb R^{V}$ be arbitrary, and let
	\begin{equation}\label{eq:projected-target}
		P^{*}:=\operatorname{Proj}_{C(G)}P
		=\operatorname*{arg\,min}_{Q\in C(G)}\|P-Q\|^{2}.
	\end{equation}
	Then the solution $f(t)$ of \eqref{eq:flow} satisfies
	\begin{equation}\label{eq:projection-curvature}
		\lim_{t\to\infty}p(f(t))=P^{*}.
	\end{equation}
	Moreover, the conformal factors satisfy
	\begin{equation}\label{eq:projection-factor}
		\lim_{t\to\infty}\frac{f(t)}{t}=P-P^{*}.
	\end{equation}
\end{theorem}
\begin{proof}
	Set $q(t)=p(f(t))$ and $E^{*}=\|P-P^{*}\|^{2}$. By the defining property
	of the Euclidean projection in \eqref{eq:projected-target},
	\begin{equation}\label{eq:proj-ineq}
		\langle P-P^{*},Q-P^{*}\rangle\le0,\qquad Q\in C(G).
	\end{equation}
	Expanding $\|Q-P\|^{2}$ and using \eqref{eq:proj-ineq} yields
	\begin{equation}\label{eq:projection-gap}
		\|Q-P^{*}\|^{2}\le\|Q-P\|^{2}-E^{*},\qquad Q\in C(G).
	\end{equation}
	
	Consider the energy $\bar F_{P^{*}}(f):=F(f)-\langle P^{*},f\rangle$.
	Since $P^{*}\in C(G)$, it is bounded below by Theorem~\ref{thm:coercivity}(i).
	Along the original flow \eqref{eq:flow}, we obtain
	\begin{equation}\label{eq:projection-energy-dissipation}
		\begin{aligned}
			\frac{d}{dt}\bar F_{P^{*}}(f(t))
			&=\langle q-P^{*},P-q\rangle\\
			&=-\scalebox{1.2}{$\frac12$}
			\bigl(\|q-P\|^{2}-E^{*}+\|q-P^{*}\|^{2}\bigr)\\
			&\le-\scalebox{1.2}{$\frac12$}\bigl(\|q-P\|^{2}-E^{*}\bigr).
		\end{aligned}
	\end{equation}
	Integrating \eqref{eq:projection-energy-dissipation} and using the
	lower bound for $\bar F_{P^{*}}$ gives
	\begin{equation}\label{eq:projection-integrability}
		\int_0^{\infty}\bigl(\|q(t)-P\|^{2}-E^{*}\bigr)\,dt
		\le 2\bigl(\bar F_{P^{*}}(f^{0})-\inf\bar F_{P^{*}}\bigr)<\infty.
	\end{equation}
	By \eqref{eq:p-in-ri}, $q(t)\in C(G)$, so the integrand in
	\eqref{eq:projection-integrability} is nonnegative by
	\eqref{eq:projection-gap}. It is also nonincreasing by the Lyapunov
	property in Proposition~\ref{prop:lyapunov}. Hence
	\[
	\|q(t)-P\|^{2}-E^{*}\longrightarrow0.
	\]
	Applying \eqref{eq:projection-gap} with $Q=q(t)$ proves
	\eqref{eq:projection-curvature}.
	
	Finally, by the flow equation \eqref{eq:flow} and the curvature
	limit \eqref{eq:projection-curvature}, we have
	\[
	\lim_{t\to\infty}\dot f(t)
	=\lim_{t\to\infty}(P-q(t))=P-P^{*}.
	\]
	Integrating the flow equation,
	we obtain
	\[
	\begin{aligned}
		\lim_{t\to\infty}\frac{f(t)}{t}
		&=\lim_{t\to\infty}\left(
		\frac{f^{0}}{t}
		+\frac{1}{t}\int_0^t\dot f(s)\,ds\right)\\
		&=\lim_{t\to\infty}\dot f(t)\\
		&=P-P^{*},
	\end{aligned}
	\]
	which proves \eqref{eq:projection-factor}.
\end{proof}

\begin{corollary}
\label{thm:boundary}
	Let $P\in\operatorname{relbd}C(G)$ and $f^{0}\in\mathbb R^{V}$.
	Then the solution of \eqref{eq:flow} satisfies
	\[
	\lim_{t\to\infty}p(f(t))=P,
	\]
	while the conformal factors diverge sublinearly, in the sense that
	\begin{equation}\label{eq:boundary-divergence}
		\lim_{t\to\infty}\|f(t)\|=+\infty,
		\qquad \lim_{t\to\infty}\frac{f(t)}{t}=0.
	\end{equation}
\end{corollary}
\begin{proof}
	Since $P\in C(G)$, its projection is $P^{*}=P$. The curvature limit
	and the second limit in \eqref{eq:boundary-divergence} follow from
	\eqref{eq:projection-curvature} and \eqref{eq:projection-factor}.
	
	If $\|f(t)\|$ did not tend to infinity, there would exist a sequence
	$t_k\to\infty$ such that $f(t_k)$ is bounded. Passing to a subsequence,
	we may assume $f(t_k)\to f_{\infty}\in\mathbb R^{V}$. By continuity of $p$,
	\[
	p(f_{\infty})=\lim_{k\to\infty}p(f(t_k))=P.
	\]
	This contradicts \eqref{eq:p-in-ri}, since $P\in\operatorname{relbd}C(G)$.
	Therefore $\|f(t)\|\to+\infty$.
\end{proof}

\section{Prescribed curvature flow on grid graphs}\label{sec:bipartite}

\subsection{Bipartite graphs}\label{subsec:bipartite-flow}

For bipartite graphs, the Gauss--Bonnet identity
\eqref{eq:sum-form} can be refined as follows.

\begin{proposition}[Bipartite Gauss--Bonnet identity,
	cf.~{\cite[Prop.~3.5]{Devriendt}}]
	\label{prop:bipartite-gb}
	Let $G$ be a bipartite graph with bipartition $V=B\sqcup W$.
	For every positive conductance assignment $c$, we have
	\begin{equation}\label{eq:bipartite-gb}
		\sum_{i\in B}p_i(c)=\frac{|B|-|W|+1}{2},
		\qquad
		\sum_{j\in W}p_j(c)=\frac{|W|-|B|+1}{2}.
	\end{equation}
\end{proposition}
\begin{proof}
	Since every edge has exactly one endpoint in $B$,
	Foster's theorem \cite{Foster} yields
	\[
	\begin{aligned}
		\sum_{i\in B}p_i(c)
		&=|B|-\scalebox{1.2}{$\frac12$}
		\sum_{i\in B}\sum_{j\sim i}r_{ij}\\
		&=|B|-\scalebox{1.2}{$\frac12$}
		\sum_{e\in E}r_e\\
		&=|B|-\scalebox{1.2}{$\frac12$}(|V|-1)\\
		&=\frac{|B|-|W|+1}{2}.
	\end{aligned}
	\]
	The identity on $W$ follows by symmetry.
\end{proof}

\subsection{Grid graphs}\label{subsec:grids}

We now apply the prescribed conformal curvature flow
to grid graphs.
Devriendt \cite[Conjecture~6.8]{Devriendt} conjectured
that $P_m\times P_n$ is RN for all $m,n\ge2$.
This conjecture was subsequently proved by combinatorial
methods \cite{AgrahariEtAl,GuoSunYang}.
Here we give an alternative proof via the prescribed
conformal curvature flow.

When $mn$ is even, $P_m\times P_n$ is Hamiltonian
and hence resistance positive (RP) by \cite{Devriendt}.
We therefore focus on the case where both $m$ and $n$
are odd, for which we further characterize all attainable
nonnegative resistance curvatures.

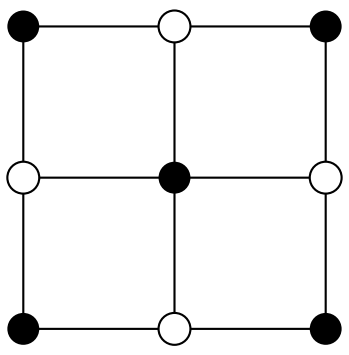
\begin{figure}[htbp]
	\centering
	\begin{tikzpicture}[scale=1]
		\foreach \j in {0,1,2}
		\draw (0,\j)--(2,\j);
		\foreach \i in {0,1,2}
		\draw (\i,0)--(\i,2);
		
		\foreach \i in {0,1,2}
		\foreach \j in {0,1,2}{
			\pgfmathtruncatemacro{\parity}{mod(\i+\j,2)}
			\ifnum\parity=0
			\fill[black] (\i,\j) circle (3pt);
			\else
			\draw[fill=white] (\i,\j) circle (3pt);
			\fi
		}
		
	\end{tikzpicture}
	\caption{The checkerboard bipartition of the
		$3\times3$ grid, where $\bullet$ and $\circ$ denote
		vertices in $B$ and $W$, respectively.}
	\label{fig:grid-bipartition}
\end{figure}

Let $G=P_m\times P_n$ with $m,n\ge3$ both odd, and let
$V=B\sqcup W$ be the checkerboard bipartition determined by
requiring all four corner vertices to belong to $B$
(see Figure~\ref{fig:grid-bipartition}).
Then $|B|=|W|+1$, and the bipartite Gauss--Bonnet identity
in Proposition~\ref{prop:bipartite-gb} gives
\begin{equation}\label{eq:grid-gb}
	\sum_{i\in B}p_i(c)=1,\qquad
	\sum_{j\in W}p_j(c)=0.
\end{equation}
Consequently, any nonnegative resistance curvature is
supported on $B$. We therefore consider prescribed curvature
vectors $P$ satisfying
\begin{equation}\label{eq:grid-target}
	P_i\ge0,\quad i\in B;\qquad
	P_j=0,\quad j\in W;\qquad
	\sum_{i\in B}P_i=1.
\end{equation}

To characterize the curvature limits of the flow for targets
satisfying \eqref{eq:grid-target}, we use the following result
on Hamilton paths in odd grids.

\begin{lemma}[\cite{ItaiEtAl}]
	\label{lem:hamilton}
	Let $G=P_m\times P_n$ with $m,n\ge3$ both odd.
	For any two distinct vertices $a,b\in B$, there exists
	a Hamilton path of $G$ with endpoints $a$ and $b$.
\end{lemma}

We prove the curvature convergence on odd grids.
\begin{theorem}
\label{thm:grid-convergence}
	For any target $P$ satisfying \eqref{eq:grid-target},
	$p(f(t))\to P$ as $t\to\infty$ if and only if
	\begin{equation}\label{eq:grid-half}
		P_i\le\scalebox{1.2}{$\frac12$},\qquad i\in B.
	\end{equation}
\end{theorem}

\begin{proof}
	The necessity follows from the pointwise curvature bound
	\eqref{eq:p-bounds-eq}.
	
	For the sufficiency, consider the polytope
	\[
	\mathcal K_B=
	\Bigl\{
	Q\in\mathbb R^{V}:
	Q_j=0,\ j\in W,\
	0\le Q_i\le\scalebox{1.2}{$\frac12$},\ i\in B,\
	\sum_{i\in B}Q_i=1
	\Bigr\}.
	\]
	Let $\operatorname{Ext}(\mathcal K_B)$ denote the set of extreme
	points of $\mathcal K_B$. We claim that
	\begin{equation}\label{eq:SB-extreme}
		\operatorname{Ext}(\mathcal K_B)
		=
		\left\{
		\scalebox{1.2}{$\frac12$}(\mathbf e_a+\mathbf e_b):
		a,b\in B,\ a\neq b
		\right\}.
	\end{equation}
	
	Let $Q\in\operatorname{Ext}(\mathcal K_B)$.
	If there exist distinct vertices $i,j\in B$ such that
	$0<Q_i,Q_j<\scalebox{1.2}{$\frac12$}$, then for all
	sufficiently small $\varepsilon>0$,
	\[
	Q^{\pm}:=Q\pm\varepsilon(\mathbf e_i-\mathbf e_j)
	\in\mathcal K_B,
	\qquad
	Q=\scalebox{1.2}{$\frac12$}(Q^{+}+Q^{-}),
	\]
	contradicting the extremality of $Q$.
	Thus at most one coordinate of $Q$ lies strictly between
	$0$ and $\scalebox{1.2}{$\frac12$}$.
	Suppose that such a coordinate $Q_k$ exists and that
	$\ell$ coordinates of $Q$ are equal to
	$\scalebox{1.2}{$\frac12$}$. Then
	\[
	1=\sum_{i\in B}Q_i=\frac{\ell}{2}+Q_k,
	\]
	which implies
	\[
	0<Q_k=\frac{2-\ell}{2}
	<\scalebox{1.2}{$\frac12$}.
	\]
	This is impossible since $\ell$ is an integer.
	Therefore,
	\[
	Q_i\in\left\{0,\scalebox{1.2}{$\frac12$}\right\},
	\qquad i\in B.
	\]
	Since $\sum_{i\in B}Q_i=1$, exactly two coordinates of $Q$
	are equal to $\scalebox{1.2}{$\frac12$}$. Hence
	\[
	Q=\scalebox{1.2}{$\frac12$}(\mathbf e_a+\mathbf e_b)
	\]
	for some distinct vertices $a,b\in B$.
	
	Conversely, for distinct vertices $a,b\in B$, suppose that
	\[
	\scalebox{1.2}{$\frac12$}(\mathbf e_a+\mathbf e_b)
	=\theta Q^{(1)}+(1-\theta)Q^{(2)},
	\qquad 0<\theta<1,
	\]
	where $Q^{(1)},Q^{(2)}\in\mathcal K_B$.
	Comparing the coordinates on both sides gives
	\[
	\theta Q_i^{(1)}+(1-\theta)Q_i^{(2)}
	=
	\begin{cases}
		\scalebox{1.2}{$\frac12$}, & i\in\{a,b\},\\
		0, & i\notin\{a,b\}.
	\end{cases}
	\]
	Since $0\le Q_i^{(k)}\le\scalebox{1.2}{$\frac12$}$
	for $k=1,2$ and $0<\theta<1$, we must have
	\[
	Q_i^{(1)}=Q_i^{(2)}
	=
	\begin{cases}
		\scalebox{1.2}{$\frac12$}, & i\in\{a,b\},\\
		0, & i\notin\{a,b\}.
	\end{cases}
	\]
	Consequently,
	\[
	Q^{(1)}=Q^{(2)}
	=\scalebox{1.2}{$\frac12$}(\mathbf e_a+\mathbf e_b),
	\]
	which establishes the reverse inclusion in
	\eqref{eq:SB-extreme}.
	
	By Lemma~\ref{lem:hamilton}, for any two distinct vertices
	$a,b\in B$, there exists a Hamilton path $T$ of $G$ with
	endpoints $a$ and $b$. Since $T$ is a spanning tree, by the
	definition of the incidence matrix in \eqref{eq:incidence},
	we have
	\[
	(A\mathbf 1_T)_i
	=\sum_{j\sim i}(\mathbf 1_T)_{ij}
	=
	\begin{cases}
		1, & i\in\{a,b\},\\
		2, & i\in V\setminus\{a,b\}.
	\end{cases}
	\]
	Consequently,
	\[
	A\mathbf 1_T=2\mathbf 1_V-\mathbf e_a-\mathbf e_b.
	\]
	Substituting this identity into \eqref{eq:Phi} yields
	\begin{equation}\label{eq:hamilton-curvature}
		\Phi(\mathbf 1_T)
		=\mathbf 1_V-\scalebox{1.2}{$\frac12$}A\mathbf 1_T
		=\scalebox{1.2}{$\frac12$}(\mathbf e_a+\mathbf e_b)
		\in C(G).
	\end{equation}
	Combining \eqref{eq:SB-extreme} with
	\eqref{eq:hamilton-curvature} and using the convexity of $C(G)$,
	we obtain
	\[
	\mathcal K_B
	=\operatorname{conv}\bigl(\operatorname{Ext}(\mathcal K_B)\bigr)
	\subseteq C(G).
	\]
	Since $P\in\mathcal K_B$ by \eqref{eq:grid-target} and
	\eqref{eq:grid-half}, we have
	\[
	P^{*}=\operatorname{Proj}_{C(G)}P=P.
	\]
	Consequently, Theorem~\ref{thm:projection} yields
	\[
	\lim_{t\to\infty}p(f(t))=P.
	\]
\end{proof}

Condition \eqref{eq:grid-half} guarantees convergence of the
curvature, but not necessarily convergence of the conductances to a
positive limit. To characterize nondegenerate convergence, We next construct a particular nonnegative curvature vector in
$\operatorname{ri}C(G)$, where $C(G)$ is the curvature polytope
defined in \eqref{eq:C}.

For an arbitrary grid
$G=P_m\times P_n$ with $m,n\ge2$, let
$\mathcal C\subseteq V$ denote the set of its four corners and define
the \emph{corner curvature}
\begin{equation}\label{eq:corner}
	P_i^{0}=
	\begin{cases}
		\scalebox{1.2}{$\frac14$}, & i\in\mathcal C,\\[2pt]
		0, & \text{otherwise}.
	\end{cases}
\end{equation}

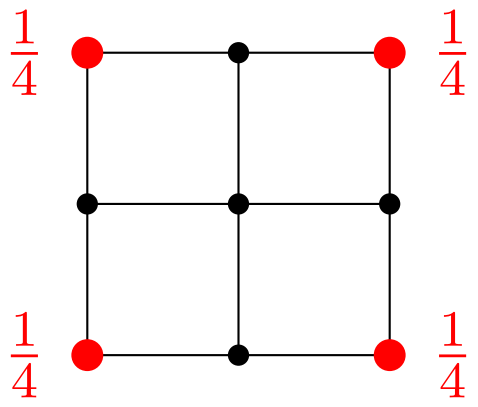
\begin{figure}[htbp]
	\centering
	\begin{tikzpicture}[scale=1]
		\foreach \j in {0,1,2}
		\draw (0,\j)--(2,\j);
		\foreach \i in {0,1,2}
		\draw (\i,0)--(\i,2);
		
		\foreach \i in {0,1,2}
		\foreach \j in {0,1,2}
		\fill (\i,\j) circle (2pt);
		
		\foreach \i in {0,2}
		\foreach \j in {0,2}
		\fill[red] (\i,\j) circle (3pt);
		
		\node[red, left=4pt]  at (0,0) {\scalebox{1.2}{$\frac14$}};
		\node[red, left=4pt]  at (0,2) {\scalebox{1.2}{$\frac14$}};
		\node[red, right=4pt] at (2,0) {\scalebox{1.2}{$\frac14$}};
		\node[red, right=4pt] at (2,2) {\scalebox{1.2}{$\frac14$}};
	\end{tikzpicture}
	\caption{The corner curvature $P^{0}$ on the $3\times 3$ grid.}
	\label{fig:corner-curvature1}
\end{figure}

We use the snake Hamilton paths appearing in
\cite{AgrahariEtAl,GuoSunYang}.
The average of their incidence vectors in dimension two
is precisely the vector $a^0$ defined below,
cf.~\cite[Lemma~4.5]{GuoSunYang}.
We establish an edge-exchange property of these paths
to derive a quantitative oscillation estimate for the
spanning-tree log-partition function.

\begin{figure}[htbp]
	\centering
	\begin{tikzpicture}[scale=1]
		\foreach \j in {0,1,2}
		\draw[gray!40,thin] (0,\j)--(2,\j);
		\foreach \i in {0,1,2}
		\draw[gray!40,thin] (\i,0)--(\i,2);
		
		\draw[red,very thick] (1,1)--(2,1);
		\draw[blue,very thick] (1,1)--(1,2);
		
		\fill[black] (1,1) circle (1.8pt);
		
		\foreach \i in {0,1,2}
		\foreach \j in {0,1,2}
		\fill (\i,\j) circle (1.2pt);
		
		\node[right] at (2,1) {\small $e$};
		\node[above] at (1,2) {\small $f$};
		\node[below left] at (1,1) {\small $v$};
		
		\node at (1,-0.55) {\small Perpendicular edges};
	\end{tikzpicture}
	\caption{Two perpendicular edges $e$ and $f$ sharing a common vertex $v$.}
	\label{fig:perpendicular}
\end{figure}
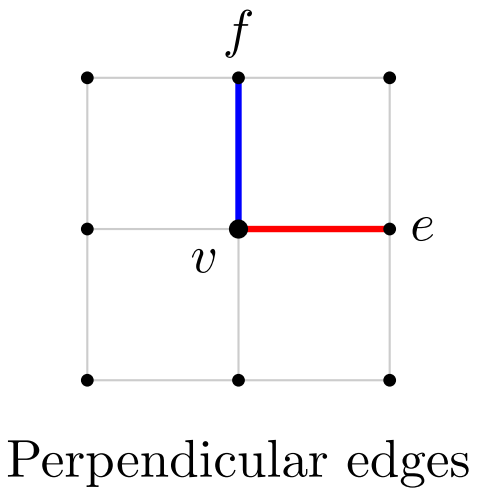

A \textbf{horizontal snake} is formed by all horizontal edges
together with vertical edges alternating between the left
and right boundaries.
A \textbf{vertical snake} is defined analogously by
interchanging the roles of rows and columns;
see Figure~\ref{fig:snakes}.
Two edges are \textbf{perpendicular} if they share a common vertex and
one is horizontal while the other is vertical; see
Figure~\ref{fig:perpendicular}. 
\begin{figure}[htbp]
	\centering
	\begin{tikzpicture}[scale=1]
		\foreach \j in {0,1,2}
		\draw[gray!40,thin] (0,\j)--(2,\j);
		\foreach \i in {0,1,2}
		\draw[gray!40,thin] (\i,0)--(\i,2);
		
		\draw[blue,very thick,line join=round]
		(0,2)--(2,2)--(2,1)--(0,1)--(0,0)--(2,0);
		
		\foreach \i in {0,1,2}
		\foreach \j in {0,1,2}
		\fill (\i,\j) circle (1.5pt);
		
		\node at (1,-0.55) {\small (a) Horizontal snake};
	\end{tikzpicture}
	\qquad\qquad
	\begin{tikzpicture}[scale=1]
		\foreach \j in {0,1,2}
		\draw[gray!40,thin] (0,\j)--(2,\j);
		\foreach \i in {0,1,2}
		\draw[gray!40,thin] (\i,0)--(\i,2);
		
		\draw[blue,very thick,line join=round]
		(0,2)--(0,0)--(1,0)--(1,2)--(2,2)--(2,0);
		
		\foreach \i in {0,1,2}
		\foreach \j in {0,1,2}
		\fill (\i,\j) circle (1.5pt);
		
		\node at (1,-0.55) {\small (b) Vertical snake};
	\end{tikzpicture}
	\caption{Horizontal and vertical snake spanning trees on the $3\times3$ grid.}
	\label{fig:snakes}
\end{figure}
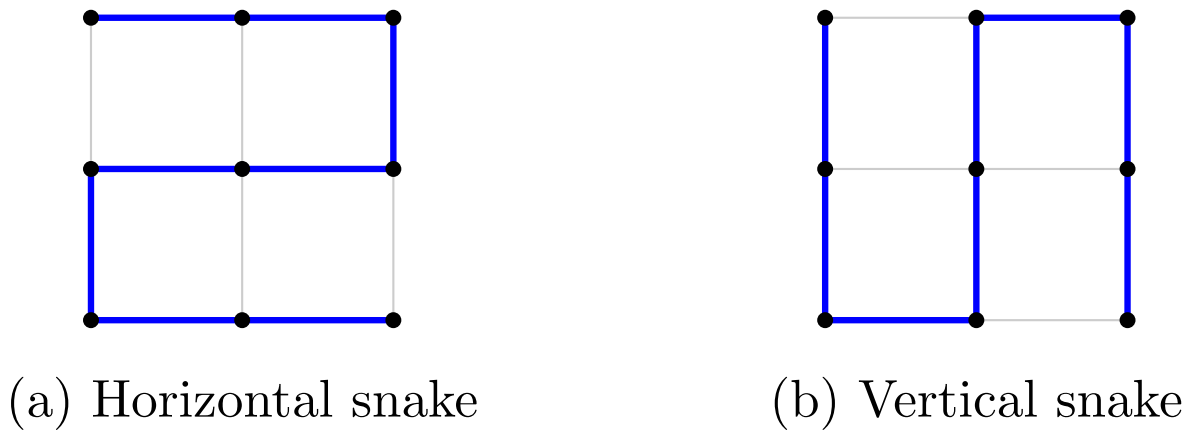 

Snake spanning trees can be used to realize the prescribed curvature \eqref{eq:corner}.
\begin{lemma}\label{lem:snake}
	Let $G=P_m\times P_n$ with $m,n\ge2$.
	Let $T_1,T_2$ be the two horizontal snakes and
	$T_3,T_4$ the two vertical snakes.
	Let $E_{\partial}\subseteq E$ denote the edge set of the
	outer boundary cycle of $G$. Define $a^0\in\mathbb R^E$ by
	\begin{equation}\label{eq:a0}
		a_e^0=
		\begin{cases}
			\scalebox{1.2}{$\frac34$}, & e\in E_{\partial},\\
			\scalebox{1.2}{$\frac12$}, & e\in E\setminus E_{\partial}.
		\end{cases}
	\end{equation}
	Then
	\[
	a^{0}=\frac14\sum_{k=1}^{4}\mathbf 1_{T_k}.
	\]
	Moreover, for any pair of perpendicular edges $e,f$,
	there exists $k\in\{1,2,3,4\}$ such that
	$e\notin T_k$, $f\in T_k$, and $T_k+e-f$
	is a spanning tree of $G$.
\end{lemma}
\begin{proof}
	By construction, each edge on the outer boundary cycle
	belongs to exactly three of the four snakes, whereas every
	other edge belongs to exactly two. Therefore, by \eqref{eq:a0},
	\[
	a^{0}=\frac14\sum_{k=1}^{4}\mathbf 1_{T_k}.
	\]
	
	For the exchange property, let $e=vu$ and $f=vw$
	be perpendicular edges. By symmetry, we may assume
	that $e$ is horizontal and $f$ is vertical.
	
	Choose the vertical snake $T_k$ whose connector between
	the columns of $v$ and $u$ lies on the top boundary
	if $w$ is above $v$, and on the bottom boundary if $w$
	is below $v$ (see Figure~\ref{fig:snake-exchange}).
	By this choice,
	\[
	e\notin T_k,\qquad f\in T_k.
	\]
	Let $P$ denote the edge set of the unique path from $v$ to $u$
	in $T_k$. By the choice of $T_k$, this path starts with $f$, so
	\[
	e\notin T_k,\qquad f\in P\subseteq T_k.
	\]
	Since $T_k$ is a spanning tree, adding $e$ to $T_k$ creates
	exactly one cycle, whose edge set is $P\cup\{e\}$. As $f\in P$,
	removing $f$ destroys this cycle without disconnecting the graph.
	Consequently, $T_k+e-f$ is a spanning tree of $G$.
	
	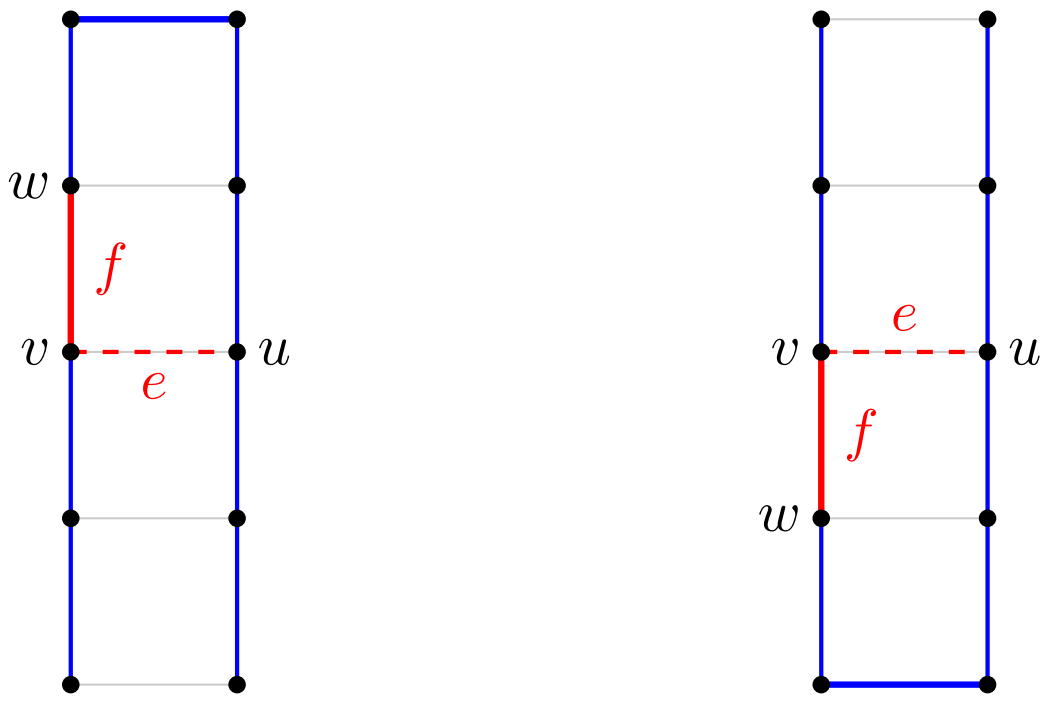
\begin{figure}[htbp]
		\centering
		\begin{tikzpicture}[scale=1.1]
			\foreach \j in {0,...,4}
			\draw[gray!40,thin] (0,\j)--(1,\j);
			
			\draw[blue,thick] (0,0)--(0,4);
			\draw[blue,thick] (1,0)--(1,4);
			\draw[blue,very thick] (0,4)--(1,4);
			
			\draw[red,thick,dashed] (0,2)--(1,2)
			node[midway,below] {$e$};
			\draw[red,very thick] (0,2)--(0,3)
			node[midway,right] {$f$};
			
			\foreach \i in {0,1}
			\foreach \j in {0,...,4}
			\fill (\i,\j) circle (1.5pt);
			
			\node[left]  at (0,2) {$v$};
			\node[right] at (1,2) {$u$};
			\node[left]  at (0,3) {$w$};
			
			\node at (0.5,-0.65) {\small (a) Top boundary};
		\end{tikzpicture}
		\qquad\qquad
		\begin{tikzpicture}[scale=1.1]
			\foreach \j in {0,...,4}
			\draw[gray!40,thin] (0,\j)--(1,\j);
			
			\draw[blue,thick] (0,0)--(0,4);
			\draw[blue,thick] (1,0)--(1,4);
			\draw[blue,very thick] (0,0)--(1,0);
			
			\draw[red,thick,dashed] (0,2)--(1,2)
			node[midway,above] {$e$};
			\draw[red,very thick] (0,2)--(0,1)
			node[midway,right] {$f$};
			
			\foreach \i in {0,1}
			\foreach \j in {0,...,4}
			\fill (\i,\j) circle (1.5pt);
			
			\node[left]  at (0,2) {$v$};
			\node[right] at (1,2) {$u$};
			\node[left]  at (0,1) {$w$};
			
			\node at (0.5,-0.65) {\small (b) Bottom boundary};
		\end{tikzpicture}
		\caption{Edge exchange in a vertical snake:
			(a) $w$ lies above $v$;
			(b) $w$ lies below $v$.
			In both cases, the unique path in $T_k$ from $v$ to $u$
			starts with $f$.}
		\label{fig:snake-exchange}
	\end{figure}
\end{proof}

We prove the oscillation bound in the following lemma.
\begin{lemma}
\label{lem:oscillation}
	Let $G=P_m\times P_n$ with $m,n\ge2$, and let $H$
	and $a^{0}$ be defined by \eqref{eq:H} and \eqref{eq:a0},
	respectively. Define $L_0:\mathbb R^{E}\to\mathbb R$ by
	\begin{equation}\label{eq:L0}
		L_0(u)
		=H(u)-\langle a^{0},u\rangle
		=\ln\sum_{T\in\mathcal T(G)}
		e^{\langle u,\mathbf 1_T-a^{0}\rangle}.
	\end{equation}
	Then, for every $u\in\mathbb R^{E}$,
	\[
	\max_{e\in E}u_e-\min_{e\in E}u_e
	\le 8(m+n-1)L_0(u).
	\]
\end{lemma}
\begin{proof}
	By \eqref{eq:H}, we have $H(u)\ge\langle u,\mathbf 1_S\rangle$
	for every spanning tree $S$ of $G$. Using the representation
	$a^{0}=\scalebox{1.2}{$\frac14$}\sum_{k=1}^{4}\mathbf 1_{T_k}$ of the vector
	defined in \eqref{eq:a0}, we obtain
	\begin{align*}
		4L_0(u)
		&=4H(u)-4\langle a^{0},u\rangle\\
		&=\sum_{k=1}^{4}
		\bigl(H(u)-\langle u,\mathbf 1_{T_k}\rangle\bigr).
	\end{align*}
	where each summand is nonnegative. In particular,
	\[
	0\le H(u)-\langle u,\mathbf 1_{T_k}\rangle
	\le 4L_0(u),
	\qquad k=1,\ldots,4.
	\]
	
	Let $e,f$ be perpendicular edges. By Lemma~\ref{lem:snake},
	there exists $k\in\{1,2,3,4\}$ such that
	$e\notin T_k$, $f\in T_k$, and $T'=T_k+e-f$
	is a spanning tree of $G$. Thus
	\[
	\mathbf 1_{T'}
	=\mathbf 1_{T_k}+\mathbf 1_{\{e\}}-\mathbf 1_{\{f\}},
	\]
	and consequently,
	\begin{align*}
		u_e-u_f
		&=\langle u,\mathbf 1_{T'}-\mathbf 1_{T_k}\rangle\\
		&\le H(u)-\langle u,\mathbf 1_{T_k}\rangle\\
		&\le 4L_0(u).
	\end{align*}
	Interchanging $e$ and $f$, we obtain
	\begin{equation}\label{eq:local-oscillation}
		|u_e-u_f|\le 4L_0(u)
	\end{equation}
	for every pair of perpendicular edges.
	
	We now extend \eqref{eq:local-oscillation} to arbitrary
	edges $e,e'\in E$. Choose endpoints $x$ of $e$ and $y$ of $e'$.
	Since $G=P_m\times P_n$, there exists a path from $x$ to $y$
	of length at most $m+n-2$. Appending $e$ and $e'$ to the edge sequence of this path
	and deleting consecutive repetitions, we obtain a chain
	of at most $m+n$ edges from $e$ to $e'$.
	
	Between any two consecutive parallel edges, we insert
	an auxiliary edge perpendicular to both at their common
	vertex (see Figure~\ref{fig:perpendicular-chain}).
	The assumption $m,n\ge2$ guarantees the existence of such
	an auxiliary edge. Inserting at most $m+n-1$ auxiliary edges,
	we obtain a chain of perpendicular edges
	\[
	e=e_0,e_1,\ldots,e_N=e',
	\qquad N\le 2(m+n-1),
	\]
	that is, $e_{j-1}$ and $e_j$ are perpendicular for every
	$j=1,\ldots,N$.
	
	\begin{figure}[htbp]
		\centering
		\begin{tikzpicture}[scale=0.85]
			
			\begin{scope}
				\draw[gray!60,thin] (0,0) grid (4,4);
				
				\draw[red,very thick,line join=round]
				(0,0)--(1,0)--(2,0)
				--(2,1)--(2,2)--(3,2)--(4,2);
				
				\foreach \i in {0,...,4}
				\foreach \j in {0,...,4}
				\fill (\i,\j) circle (1.5pt);
				
				\node[red,below] at (0.5,0) {$e$};
				\node[red,above] at (3.5,2) {$e'$};
				
				\node[font=\small] at (2,-0.9)
				{(a) Incident edge chain};
			\end{scope}
			
			\draw[->,thick] (4.5,2)--(5.5,2);
			
			\begin{scope}[xshift=6cm]
				\draw[gray!60,thin] (0,0) grid (4,4);
				
				\draw[red,very thick,line join=round]
				(0,0)--(1,0)--(2,0)
				--(2,1)--(2,2)--(3,2)--(4,2);
				
				\draw[blue,very thick] (1,0)--(1,1);
				\draw[blue,very thick] (2,1)--(3,1);
				\draw[blue,very thick] (3,2)--(3,3);
				
				\foreach \i in {0,...,4}
				\foreach \j in {0,...,4}
				\fill (\i,\j) circle (1.5pt);
				
				\node[red,below] at (0.5,0) {$e$};
				\node[red,above] at (3.5,2) {$e'$};
				
				\node[font=\small] at (2,-0.9)
				{(b) Perpendicular edge chain};
			\end{scope}
			
		\end{tikzpicture}
		\caption{Construction of a perpendicular edge chain
			from $e$ to $e'$. Auxiliary edges (blue) are inserted
			between consecutive parallel edges of the original
			chain (red), so that every consecutive pair in the
			resulting chain is perpendicular.}
		\label{fig:perpendicular-chain}
	\end{figure}
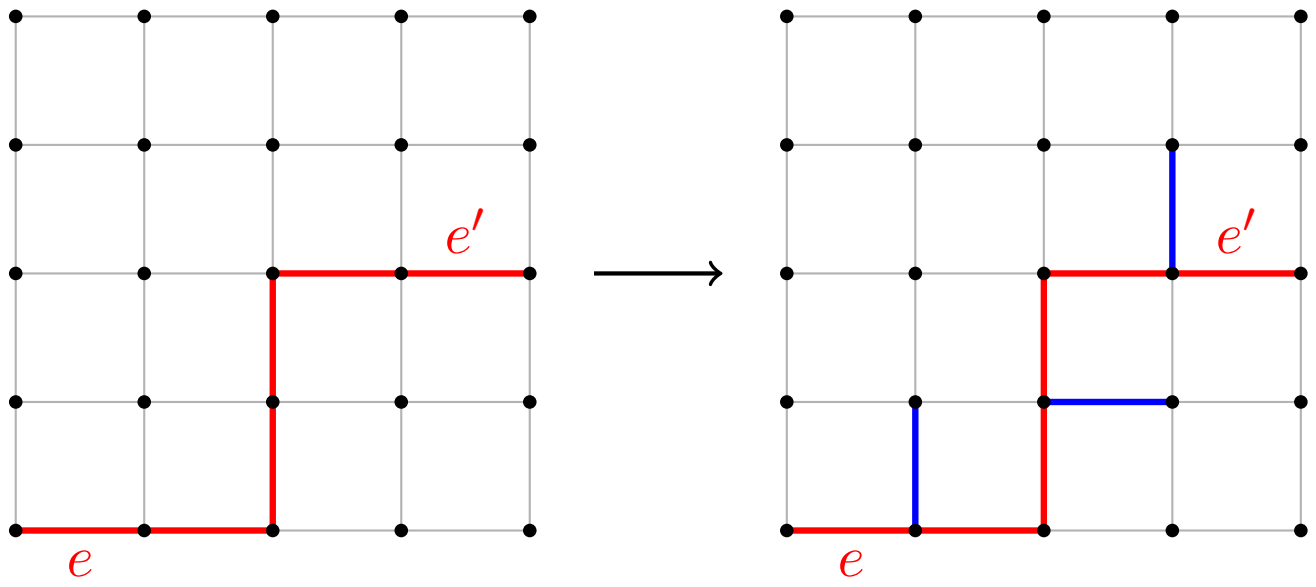
	
	Applying \eqref{eq:local-oscillation} along this chain,
	we obtain
	\begin{align*}
		|u_e-u_{e'}|
		&\le \sum_{j=1}^{N}|u_{e_j}-u_{e_{j-1}}|\\
		&\le 4N L_0(u)\\
		&\le 8(m+n-1)L_0(u).
	\end{align*}
	Since $e,e'\in E$ are arbitrary, we conclude that
	\[
	\max_{e\in E}u_e-\min_{e\in E}u_e
	\le 8(m+n-1)L_0(u).
	\]
\end{proof}

The next is the coercivity of the energy function.
\begin{lemma}\label{lem:coercivity-P0}
	Let $G=P_m\times P_n$ with $m,n\ge2$, and let
	$P^{0}$ be the corner curvature defined in \eqref{eq:corner}.
	Then $P^{0}\in C(G)$. For any positive background
	conductance $c^{0}$, the energy functional \eqref{eq:barF}
	with target $P^{0}$,
	\[
	\bar F(f)=F(f)-\langle P^{0},f\rangle,
	\]
	is coercive on $N^{\perp}$, where
	$N=\operatorname{span}\{\mathbf 1_B,\mathbf 1_W\}$
	for the bipartition $V=B\sqcup W$ of $G$.
\end{lemma}

\begin{proof}
	Recall that $a^{0}$ in \eqref{eq:a0} satisfies
	$a^{0}=\scalebox{1.2}{$\frac14$}
	\sum_{k=1}^{4}\mathbf 1_{T_k}$.
	A direct computation gives
	\[
	Aa^{0}=2(\mathbf 1_V-P^{0}).
	\]
	Hence, by \eqref{eq:Phi} and the affinity of $\Phi$,
	\[
	P^{0}
	=\mathbf 1_V-\frac12 Aa^{0}
	=\Phi(a^{0})
	=\frac14\sum_{k=1}^{4}\Phi(\mathbf 1_{T_k})
	\in C(G).
	\]
	
	Let $c^{0}$ be an arbitrary positive background
	conductance and write $u^{0}=\ln c^{0}$.
	Recall the functional
	$L_0(u)=H(u)-\langle a^{0},u\rangle$
	introduced in Lemma~\ref{lem:oscillation}.
	By \eqref{eq:F-H} and \eqref{eq:conformal-log},
	we have
	$F(f)=H(u(f))-H(u^{0})+\langle\mathbf 1_V,f\rangle$
	and $u(f)=u^{0}-\frac12 A^{\top}f$.
	Thus, for the target $P^{0}$, the function \eqref{eq:barF}
	satisfies
	\begin{equation}\label{eq:barF-L0}
		\begin{aligned}
			\bar F(f)
			&=F(f)-\langle P^{0},f\rangle\\
			&=H(u(f))-H(u^{0})
			+\scalebox{1.2}{$\frac12$}\langle Aa^{0},f\rangle\\
			&=H(u(f))-H(u^{0})
			+\langle a^{0},u^{0}-u(f)\rangle\\
			&=L_0(u(f))-L_0(u^{0}).
		\end{aligned}
	\end{equation}
	
	To establish coercivity, for $v\in\mathbb R^{E}$,
	write
	\[
	\operatorname{osc}(v)
	:=\max_{e\in E}v_e-\min_{e\in E}v_e
	=\max_{e,e'\in E}|v_e-v_{e'}|.
	\]
	Combining \eqref{eq:barF-L0} with
	Lemma~\ref{lem:oscillation}, we obtain
	\begin{equation}\label{eq:barF-lower-bound}
		\bar F(f)
		\ge \frac{\operatorname{osc}(u(f))}{8(m+n-1)}
		-L_0(u^{0}).
	\end{equation}
	It therefore suffices to show that
	$\operatorname{osc}(u(f))\to+\infty$ as
	$\|f\|\to+\infty$ in $N^{\perp}$.
	
	By the conformal relation \eqref{eq:conformal-log},
	$A^{\top}f=2(u^{0}-u(f))$, and hence
	\begin{equation}\label{eq:osc-Atf}
		\operatorname{osc}(A^{\top}f)
		\le 2\operatorname{osc}(u^{0})
		+2\operatorname{osc}(u(f)).
	\end{equation}
	Thus, we seek an estimate of $\|f\|$ in terms of
	$\operatorname{osc}(A^{\top}f)$.
	
	By the definition of $\operatorname{osc}$, we have
	\[
	\operatorname{osc}(A^{\top}f)=0
	\quad\Longleftrightarrow\quad
	A^{\top}f\in\operatorname{span}\{\mathbf 1_E\}.
	\]
	Since $G$ is biconnected, Proposition~\ref{prop:biconnected}
	further implies that
	\[
	A^{\top}f\in\operatorname{span}\{\mathbf 1_E\}
	\quad\Longleftrightarrow\quad f\in N.
	\]
	Consequently, $\operatorname{osc}(A^{\top}f)=0$
	if and only if $f\in N$.
	
	By the definition of $\operatorname{osc}$ and the linearity
	of $A^{\top}$, for any $f,g\in\mathbb R^{V}$ and
	$\lambda\in\mathbb R$, we have
	\begin{align*}
		\operatorname{osc}(A^{\top}f)&\ge 0,\\
		\operatorname{osc}(A^{\top}(\lambda f))
		&=|\lambda|\operatorname{osc}(A^{\top}f),\\
		\operatorname{osc}(A^{\top}(f+g))
		&\le \operatorname{osc}(A^{\top}f)
		+\operatorname{osc}(A^{\top}g).
	\end{align*}
	Moreover, for $f\in N^{\perp}$,
	\[
	\operatorname{osc}(A^{\top}f)=0
	\quad\Longleftrightarrow\quad
	f\in N\cap N^{\perp}=\{0\}.
	\]
	Hence the map $f\mapsto\operatorname{osc}(A^{\top}f)$
	defines a norm on $N^{\perp}$. By equivalence of norms on
	the finite-dimensional space $N^{\perp}$, there exists
	a constant $K>0$ such that
	\begin{equation}\label{eq:norm-osc}
		\|f\|\le K\operatorname{osc}(A^{\top}f),
		\qquad f\in N^{\perp}.
	\end{equation}
	Combining \eqref{eq:osc-Atf} and \eqref{eq:norm-osc},
	we obtain
	\begin{align*}
		\|f\|
		&\le K\operatorname{osc}(A^{\top}f)\\
		&\le 2K\operatorname{osc}(u^{0})
		+2K\operatorname{osc}(u(f)).
	\end{align*}
	Consequently,
	\[
	\operatorname{osc}(u(f))
	\ge \frac{\|f\|}{2K}-\operatorname{osc}(u^{0}).
	\]
	Substituting this estimate into \eqref{eq:barF-lower-bound}
	yields
	\[
	\bar F(f)
	\ge
	\frac{\|f\|}{16K(m+n-1)}
	-\frac{\operatorname{osc}(u^{0})}{8(m+n-1)}
	-L_0(u^{0}).
	\]
	Therefore, $\bar F(f)\to+\infty$ as $\|f\|\to+\infty$
	in $N^{\perp}$, proving the coercivity of $\bar F$
	on $N^{\perp}$.
\end{proof}

We are ready to prove the realization of the corner curvature.
\begin{theorem}
	\label{thm:corner}
	Let $G=P_m\times P_n$ with $m,n\ge2$, and let
	$P^{0}$ be the corner curvature defined in
	\eqref{eq:corner}. For any positive background
	conductance $c^{0}$ and any initial value
	$f(0)\in N^{\perp}$, the flow \eqref{eq:flow}
	with target $P^{0}$ exists for all $t\ge0$
	and converges exponentially to the unique
	$f^{*}\in N^{\perp}$ satisfying
	\[
	p(f^{*})=P^{0},
	\]
	where $N$ is as in Lemma~\ref{lem:coercivity-P0}.
	In particular,
	\[
	P^{0}\in\operatorname{ri}C(G).
	\]
\end{theorem}

\begin{proof}
	By Lemma~\ref{lem:coercivity-P0}, we have
	$P^{0}\in C(G)$, and the energy functional $\bar F$
	is coercive on $N^{\perp}$.
	Consider the flow \eqref{eq:flow} with target $P^{0}$
	and initial value $f(0)\in N^{\perp}$.
	
	Since $p(f(t)),P^{0}\in C(G)$, we have
	\[
	\langle P^{0}-p(f(t)),\mathbf 1_B\rangle
	=\langle P^{0}-p(f(t)),\mathbf 1_W\rangle=0.
	\]
	Recalling that $N=\operatorname{span}\{\mathbf 1_B,\mathbf 1_W\}$,
	we obtain
	\[
	\frac{df}{dt}
	=P^{0}-p(f(t))
	=-\nabla\bar F(f(t))
	\in N^{\perp}.
	\]
	Since $f(0)\in N^{\perp}$, it follows that
	$f(t)\in N^{\perp}$ along the flow.
	Moreover, the energy satisfies
	\begin{equation}\label{eq:corner-energy-dissipation}
		\begin{aligned}
			\frac{d}{dt}\bar F(f(t))
			&=\left\langle
			\nabla\bar F(f(t)),\frac{df}{dt}
			\right\rangle\\
			&=-\|\nabla\bar F(f(t))\|^{2}\\
			&=-\|p(f(t))-P^{0}\|^{2}
			\le 0.
		\end{aligned}
	\end{equation}
	Consequently, the trajectory remains in the sublevel set
	\[
	\Sigma:=
	\left\{
	f\in N^{\perp}:
	\bar F(f)\le\bar F(f(0))
	\right\},
	\]
	which is compact by the continuity and coercivity of
	$\bar F$ on $N^{\perp}$.
	By the smoothness of the vector field $P^{0}-p(f)$
	and the compactness of $\Sigma$, the flow exists for
	all $t\geq 0$, and $f(t)$ remains uniformly bounded.
	
	Integrating \eqref{eq:corner-energy-dissipation}, we obtain
	\begin{align*}
		\int_0^{+\infty}\|p(f(t))-P^{0}\|^{2}\,dt
		&=\bar F(f(0))
		-\lim_{t\to+\infty}\bar F(f(t))\\
		&\leq\bar F(f(0))
		-\inf_{f\in N^{\perp}}\bar F(f)\\
		&<+\infty.
	\end{align*}
	Hence there exists a sequence $t_j\to+\infty$ such that
	\[
	\lim_{j\to+\infty}\|p(f(t_j))-P^{0}\|=0.
	\]
	By the compactness of $\Sigma$, after passing to a
	subsequence, we may assume that
	\[
	f(t_j)\longrightarrow f^{*}\in N^{\perp}.
	\]
	The continuity of $p$ then gives
	\[
	p(f^{*})
	=\lim_{j\to+\infty}p(f(t_j))
	=P^{0}.
	\]
	Consequently, 
	$
	P^{0}=p(f^{*})\in\operatorname{ri}C(G).
	$	
	By Theorem~\ref{thm:strict-convexity}, $f^{*}$ is the
	unique conformal factor in $N^{\perp}$ satisfying
	$p(f^{*})=P^{0}$.
	Finally, since $P^{0}\in\operatorname{ri}C(G)$,
	Theorem~\ref{thm:interior} yields the exponential
	convergence of $f(t)$ to $f^{*}$.
\end{proof}

We characterize nondegenerate prescribed curvature satisfying \eqref{eq:grid-target} on odd grids.
\begin{theorem}\label{thm:grid-classification}
	Let $G=P_m\times P_n$ with $m,n\ge3$ both odd, and let $P$ satisfy \eqref{eq:grid-target}. Fix any positive
	background conductance $c^{0}$. The following are equivalent:
	\begin{enumerate}
		\item[(i)] $P$ is realized by positive conductances in the conformal class of $c^{0}$;
		\item[(ii)] for every $f(0)\in N^{\perp}$, the flow \eqref{eq:flow} with target $P$ converges to a finite
			$f^{*}\in N^{\perp}$ satisfying $p(f^{*})=P$;
		\item[(iii)] $P_i<\scalebox{1.2}{$\frac12$}$ for all $i\in B$, and $P_i>0$ for all $i\in\mathcal C$.
	\end{enumerate}
	Whenever these conditions hold, $f^{*}$ is unique and the convergence is exponential.
\end{theorem}
\begin{proof}
	By Theorems~\ref{thm:attainability} and \ref{thm:interior},
	both (i) and (ii) are equivalent to
	$P\in\operatorname{ri}C(G)$. Moreover, whenever these
	conditions hold, the realization $f^{*}\in N^{\perp}$
	is unique and the convergence of the flow is exponential.
	It remains to prove the equivalence of (i) and (iii).
	
	\medskip
	\noindent\textbf{(i) $\Rightarrow$ (iii).}
	Suppose that $P=p(f^{*})$ for some $f^{*}\in N^{\perp}$.
	By \eqref{eq:Phi}, for every spanning tree $T$,
	\[
	\Phi(\mathbf 1_T)_i
	=1-\scalebox{1.2}{$\frac12$}(A\mathbf 1_T)_i
	\le\scalebox{1.2}{$\frac12$},
	\]
	since $(A\mathbf 1_T)_i=\sum_{j\sim i}(\mathbf 1_T)_{ij}\ge1$. Moreover, since
	$\deg_G(i)\ge2$ and $G$ is connected, there is a spanning
	tree $T$ with $(A\mathbf 1_T)_i\ge2$. For such a spanning tree,
	\[
	\Phi(\mathbf 1_T)_i
	=1-\scalebox{1.2}{$\frac12$}(A\mathbf 1_T)_i
	\le0<\scalebox{1.2}{$\frac12$}.
	\]
	Since $\mu_{f^{*}}(T)>0$ for every spanning tree $T$,
	it follows from \eqref{eq:p-expectation} that
	\[
	P_i=p_i(f^{*})
	=\sum_{T\in\mathcal T(G)}
	\mu_{f^{*}}(T)\Phi(\mathbf 1_T)_i
	<\scalebox{1.2}{$\frac12$},
	\qquad i\in V.
	\]
	For each corner $i\in\mathcal C$, we have $\deg_G(i)=2$,
	so the lower bound in \eqref{eq:p-bounds-eq} gives $P_i\ge0$.
	Moreover, since $G-i$ is connected, there exists a spanning
	tree in which $i$ is a leaf. The strict positivity of its
	probability implies that
	\[
	P_i>0,\qquad i\in\mathcal C.
	\]
	This proves (iii).
	
	\medskip
	\noindent\textbf{(iii) $\Rightarrow$ (i).}
    Suppose that $P_i<\scalebox{1.2}{$\frac12$}$ for all $i\in B$ and
    $P_i>0$ for all $i\in\mathcal C$.
    We first construct $P^1\in C(G)$ such that
    $P$ is a convex combination of $P^0$ and $P^1$.
    For $0<\varepsilon<1$, define
    \[
    P^{1}:=\frac{P-\varepsilon P^{0}}{1-\varepsilon},
    \qquad
    P=\varepsilon P^{0}+(1-\varepsilon)P^{1}.
    \]
    We claim that $P^1\in \mathcal K_B$ for sufficiently small
    $\varepsilon>0$.
    Since both $P$ and $P^0$ satisfy \eqref{eq:grid-target},
    we have
    \[
    P^{1}_j=0,\quad j\in W,
    \qquad
    \sum_{i\in B}P^{1}_i=1.
    \]
    Recall that $P^0$ vanishes outside the corner set
    $\mathcal C$. Hence
    \[
    P^{1}_i=\frac{P_i}{1-\varepsilon}\ge0,
    \qquad i\in B\setminus\mathcal C.
    \]
    Since $P^1\to P$ as $\varepsilon\to0^+$,
    the assumptions $P_i>0$ for $i\in\mathcal C$ and
    $P_i<\scalebox{1.2}{$\frac12$}$ for $i\in B$ ensure that
    \[
    0\le P^{1}_i\le\frac12,\qquad i\in B,
    \]
    for sufficiently small $\varepsilon>0$.
    Thus $P^1\in \mathcal K_B\subseteq C(G)$ by
    Theorem~\ref{thm:grid-convergence}.
    
    We now show that $P\in\operatorname{ri}C(G)$.
    Fix such an $\varepsilon>0$.
    By Theorem~\ref{thm:corner} and
    \eqref{eq:curvature-direction}, there exists $r>0$
    such that $P^0+v\in C(G)$ for every $v\in N^\perp$
    with $\|v\|<r$.
    Hence, for every $w\in N^\perp$ with
    $\|w\|<\varepsilon r$, the convexity of $C(G)$ gives
    \[
    P+w
    =\varepsilon\left(P^0+\frac{w}{\varepsilon}\right)
    +(1-\varepsilon)P^1
    \in C(G).
    \]
    Together with \eqref{eq:aff-C}, this implies that
    $P\in\operatorname{ri}C(G)$, and (i) follows from
    Theorem~\ref{thm:attainability}.
\end{proof}

This gives an answer to the problem of RN for odd grids.
\begin{corollary}
	\label{cor:grid-classification}
	Every grid $P_m\times P_n$ with $m,n\ge3$
	both odd is RN.
\end{corollary}

	\par\medskip
\noindent\textbf{Acknowledgements.}
B. Hua is supported by NSFC grant no.~12371056. 

\par\medskip
\noindent\textbf{Statement of AI Use.}
ChatGPT (OpenAI) was used to
assist with exploring relevant research topics, English-language editing, and LaTeX formatting.
The authors developed the mathematical ideas and results and take full responsibility for the
content of the manuscript.
  \printbibliography

\end{document}